\documentclass[11pt]{article}
\usepackage{amsmath}
\usepackage{amsfonts}
\usepackage{amssymb}
\usepackage{amsthm}
\usepackage{graphicx}
\theoremstyle{plain}
\newtheorem{theorem}{Theorem}[section]
\newtheorem{corollary}[theorem]{Corollary}
\newtheorem{lem}[theorem]{Lemma}
\newtheorem{prob}[theorem]{Problem}
\newtheorem{prop}[theorem]{Proposition}
\theoremstyle{definition}

\newtheorem{ex}[theorem]{Example}
\theoremstyle{remark}
\newtheorem{remark}[theorem]{Remark}
\numberwithin{equation}{section}
\begin{document}
\title{Riesz Bases of Piecewise Trigonometric Functions and Inverse Sturm--Liouville Problems}
\author{Juan D. Cardona-Gutierrez, Vladislav V. Kravchenko,\\
Sergii M. Torba\\
{\small Department of Mathematics, Cinvestav, Unidad Quer\'etaro,}\\
{\small Libramiento Norponiente No. 2000, Fracc. Real de Juriquilla,}\\
{\small Quer\'etaro, Qro., C.P. 76230, M\'exico}\\
{\small jdcardona@math.cinvestav.edu.mx, vkravchenko@math.cinvestav.edu.mx,}\\
{\small storba@math.cinvestav.edu.mx}}
\date{}
\maketitle
\begin{abstract}
We study inverse Sturm--Liouville problems with real potentials
in $L^2(0,\pi)$. The data consist of a spectrum together with
endpoint values of corresponding eigenfunctions or of their derivatives. We show that
matching left- and right-normalized eigenfunctions leads to corresponding moment problems whose piecewise
trigonometric systems form Riesz bases of $L^2(0,\pi)$ for every
interior splitting point. The moment problems determine the transmutation operator
kernels and yield recovery of the potential and boundary parameters.
Converting the moment problem into a system of linear algebraic equations naturally leads to certain finite 
orthogonal projections, for which we obtain a sharp asymptotic
formula for the $L^2$ error and convergence estimates for the
means of related one-sided diagonal values of the transmutation operator
kernels. An analytic example shows that the estimate for $H^1$
potentials is sharp and that neither differentiating the
finite means nor applying the quotient formula necessarily
yields a convergent approximation to the potential.

In the framework of developed formalism, we also discuss an approach based on a Legendre
approximation of the transmutation operator kernels and compare it 
numerically with the orthogonal projection method. Numerical tests confirm that this approach lends itself to an efficient 
numerical method. 
\end{abstract}



\section{Introduction}
\label{sec:intro}

In an inverse Sturm--Liouville problem one recovers the potential
and boundary conditions from spectral data. One spectrum does
not in general suffice. Classical reconstruction uses two spectra
or one spectrum and norming constants (see, e.g., 
\cite{Borg1946,Levinson1949,Levitan1987,Marchenko1986,
FreilingYurko2001,Poschel1987,Yurko2002,Chadan1997}).

In this paper we consider two inverse Sturm--Liouville
problems in which the data consist of eigenvalues together
with endpoint values of the eigenfunctions or of their
derivatives. Let $\varphi(\rho,x)$ denote the solution of the Sturm-Liouville equation
\[
 -y''+q(x)y=\rho^2y
\]
satisfying the initial conditions
\[
 \varphi(\rho,0)=1\qquad\text{and}\qquad \varphi'(\rho,0)=h,
\]
where the potential $q$ is real and belongs to
$L^2(0,\pi)$, $\rho$ is a complex parameter which we call frequency, and $h$ is a real constant. 
As the data for inverse problems the following spectral pairs are considered. For a Robin--Robin (R-R) problem: the eigenvalues
$\lambda_n=\rho_n^2$ and the constants
$\beta_n=\varphi(\rho_n,\pi)$, while for a Robin--Dirichlet (R-D)
problem we use the eigenvalues $\mu_n=\nu_n^2$ and
$\gamma_n=\varphi'(\nu_n,\pi)$. The constants $\beta_n$ and $\gamma_n$ relate
the left- and right-normalized eigenfunctions of a corresponding problem. Following \cite{Brown2003}, we refer to them as multiplier constants. 
Related endpoint data have been studied in a number of publications
\cite{Brown2003,IsaacsonTrubowitz1983,Krv2024,Kravchenko2025,KKC2022,Poschel1987,KorotyaevChelkak2010}.

In the present work, we construct a moment problem for every
interior splitting point $x\in(0,\pi)$. Matching the
transmutation integral representations of the left- and right-normalized
eigenfunctions gives equations for the left and right transmutation operator kernels, which can be considered as two 
branches of a combined kernel, on $(0,x)$ and $(x,\pi)$. A family of related piecewise
trigonometric functions and the right-hand sides are computed
directly from the spectral pairs. We prove that the introduced family of piecewise
trigonometric functions is a Riesz basis in $L^2(0,\pi)$. 

We note that different Riesz basis are standard tools in inverse spectral problems. For example, 
Bondarenko \cite{Bondarenko2020} uses Riesz bases of
vector-valued functions to recover functions entering integral
representations of a solution and its derivative at $x=\pi$,
for problems with spectral parameter in the boundary conditions.
Bondarenko and Chitorkin \cite{BondarenkoChitorkin2023} use
a related construction to recover endpoint characteristic
functions. In both cases, a Weyl function is then constructed
and the potential is recovered by Yurko's method of spectral
mappings \cite{FreilingYurko2001,Yurko2002}.

Each moment problem uniquely determines the kernel
branches, whose one-sided diagonal values give the potential
and boundary parameters. Their difference is the constant $\omega$, which is
determined by the spectrum and can be made zero by
a constant shift of the potential. 

For finite orthogonal projections obtained from finite section approximations of the moment problems, we obtain a sharp asymptotic
formula showing that the $L^2$ error generally has order
$N^{-1/2}$. Although the individual diagonal values need not
approach those of the kernel, their means converge at each fixed
splitting point with error $o(N^{-1/2})$. For $q\in H^1(0,\pi)$,
the error is $O_x(N^{-1})$. Moreover, an analytic example
shows that this rate is sharp. The same example shows that neither differentiating the finite means
nor applying the quotient formula necessarily yields a convergent approximation to the potential. 
Therefore, in general, numerical recovery of the potential from the projected
means requires smoothing before differentiation.

We also discuss Fourier-Legendre expansions for the kernel
branches and show that this approach leads to linear systems with spherical
Bessel function entries, which appeared in recent works \cite{KKC2022,Krv2024,Kravchenko2025}. Related approaches using
Fourier--Legendre expansions and Neumann series of Bessel
functions appear in
\cite{KNT17,Kravchenko2020,KravchenkoTorba2021,
Kravchenko2023,KravchenkoMurcia2024},
see also \cite{Kir2019,Avd20241,Avd20242,KravchenkoTorbaVatulyan2025}.

Numerical examples compare the two approximations.
We recover the potential from the diagonal values or their
mean, and from the solution at spectral parameter zero of
a shifted problem. In the numerical examples considered, the Fourier-Legendre
approximation gives substantially more accurate reconstructions
than the finite orthogonal projections. The numerical study also
includes a test with perturbed spectral data. The convergence and
stability of the numerical method based on the Fourier-Legendre approximation require further study.

Other numerical methods are discussed in
\cite{Hald1978,Sacks1988,Andersson1990,Rundell1992,
Lowe1992,Brown2003,Rohrl2005,Ignatiev2008,Kammanee2009,
Gao2013,Drignei2015,Neamaty2018}.
Applications include free oscillations of the Earth
\cite{Anderssen1977,Lapwood1981}, transmission lines
\cite{Litvinenko1964,Meschanov1980}, and the conductivity of layered media
\cite{Shepelsky1994}.

Section~\ref{sec:preliminaries} presents the preliminary results.
Sections~\ref{sec:endpoint-values} and~\ref{sec:endpoint-derivatives}
give the moment formulations, Riesz basis proofs and recovery
formulas. Section~\ref{sec:finite_projections} considers finite
orthogonal projections and the Fourier-Legendre approximation;
Section~\ref{sec:numerics} gives the implementation and numerical
examples. Conclusions follow in Section~\ref{sec:conclusions}.
Appendix~\ref{app:projection_error} proves the projection estimates,
and Appendix~\ref{app:counterexample} gives an analytic example
showing sharpness of the $N^{-1}$ estimate and failure of convergence
after differentiating the finite means.

\section{Preliminaries}
\label{sec:preliminaries}
For an integer
$k\ge1$, $H^k(a,b)=W^{k,2}(a,b)$ denotes the Sobolev space of
functions whose weak derivatives through order $k$ belong to $L^2(a,b)$.

Let $q\in L^2(0,\pi)$ be real-valued and let $h,H\in\mathbb R$. We consider the Sturm--Liouville equation
\begin{equation}\label{eq:SL_main}
 -y''(x)+q(x)y(x)=\rho^2y(x),\qquad 0<x<\pi.
\end{equation}
The Robin--Robin (R-R) problem $L=L(q,h,H)$ is defined by the boundary conditions
\begin{equation*}
 y'(0)-hy(0)=0,
 \qquad
 y'(\pi)+Hy(\pi)=0,
\end{equation*}
and the Robin--Dirichlet (R-D) problem $L_0=L_0(q,h)$ by
\begin{equation*}
 y'(0)-hy(0)=0,
 \qquad
 y(\pi)=0.
\end{equation*}
Both problems are self-adjoint, have real simple spectra bounded from below,
and may have finitely many non-positive eigenvalues.  We enumerate the corresponding spectra
in increasing order as
\[
 \{\lambda_n=\rho_n^2\}_{n=0}^{\infty},
 \qquad
 \{\mu_n=\nu_n^2\}_{n=0}^{\infty}.
\]
For an eigenvalue $\lambda_n>0$ we take a corresponding frequency $\rho_n>0$, and for $\lambda_n\le0$ we take $\rho_n=i\sqrt{-\lambda_n}$. The same convention applies to $\nu_n$.  The functions entering the moment systems below are even in the spectral parameter, so the systems are independent of the choice of a square root. For the asymptotic formulas we use the roots specified above.  There is an index $N_0$ such that $\lambda_n>0$ and $\mu_n>0$ for $n\ge N_0$, let us introduce the notation $N_1=\max(N_0,1)$.  All asymptotic statements below concern $n\ge N_1$. 

Let $\varphi$, $\psi$, and $T$ be the solutions of \eqref{eq:SL_main}
defined by
\begin{align}
 \varphi(\rho,0)&=1,& \varphi^{\prime}(\rho,0)&=h,\notag\\
 \psi(\rho,\pi)&=1,& \psi^{\prime}(\rho,\pi)&=-H,\notag\\
 T(\rho,\pi)&=0,& T^{\prime}(\rho,\pi)&=1.\label{eq:T_data}
\end{align}
For every fixed $x$, these solutions and their derivatives are entire in $\lambda=\rho^2$.  With
the convention $W[u,v]=uv'-u'v$, the characteristic functions of the R-R and R-D problems are
\begin{align*}
 \Delta(\lambda)
 &=W[\psi,\varphi]
 =\varphi^{\prime}(\rho,\pi)+H\varphi(\rho,\pi),
 \\
 \Delta_0(\lambda)&=\varphi(\rho,\pi)=-W[T,\varphi],
\end{align*}
respectively.
The Wronskians do not depend on $x$ \cite[Eq.~(1.13.5)]{DLMF}, and the zeros of $\Delta$ and $\Delta_0$ are exactly the eigenvalues $\lambda_n$ and $\mu_n$.  At the corresponding eigenvalues,
\begin{align}
 \varphi(\rho_n,x)&=\beta_n\psi(\rho_n,x),
 &\beta_n:&=\varphi(\rho_n,\pi),\label{eq:beta_def}\\
 \varphi(\nu_n,x)&=\gamma_nT(\nu_n,x),
 &\gamma_n:&=\varphi^{\prime}(\nu_n,\pi).
 \label{eq:gamma_def}
\end{align}
The multiplier constants $\beta_n$ and $\gamma_n$ are nonzero.  Moreover, by Sturm's oscillation theorem the $n$th eigenfunction has exactly $n$ zeros in $(0,\pi)$, so $(-1)^n\beta_n>0$ and $(-1)^{n+1}\gamma_n>0$ for all $n$.

It is well known that the eigenvalues and endpoint values of the eigenfunctions have the following asymptotic behavior (see \cite[Theorem~1.1.3]{FreilingYurko2001}):
\begin{equation}\label{eq:asym1}
\rho_n = n + \frac{\omega}{\pi n} + \frac{\kappa_n}{n}, \qquad \nu_n = n + \frac{1}{2} + \frac{\omega_1}{\pi (n+1/2)} + \frac{\kappa_{n1}}{n+1/2}, \qquad n \rightarrow \infty , 
\end{equation}
and
\begin{equation}\label{eq:asym_phi}
\beta_n = (-1)^n + \frac{\kappa_{n2}}{n}, \qquad \gamma_n = (-1)^{n+1}\left(n+\frac{1}{2}\right) + \kappa_{n3},
\qquad n \rightarrow \infty ,
\end{equation}
where $\{\kappa_{n}\}, \{\kappa_{n1}\}, \{\kappa_{n2}\}, \{\kappa_{n3}\} \in \ell^2$. The constants $\omega$ and $\omega_1$ are defined by
\begin{equation*}
 \omega=h+H+\frac12\int_0^\pi q(t)\,dt,
 \qquad
 \omega_1=h+\frac12\int_0^\pi q(t)\,dt=\omega-H.
\end{equation*}

Additionally,
\begin{equation}\label{eq:asym_gamma_normalized}
 \frac{\gamma_n}{\nu_n}
 =(-1)^{n+1}+\frac{\widetilde\kappa_{n3}}{n+1/2},
 \qquad \{\widetilde\kappa_{n3}\}\in\ell^2.
\end{equation}
Indeed,
\[
 \frac{\gamma_n}{\nu_n}-(-1)^{n+1}
 =\frac{\kappa_{n3}
 -(-1)^{n+1}\bigl(\nu_n-(n+\frac12)\bigr)}{\nu_n},
\]
and both terms in the numerator belong to $\ell^2$, which gives \eqref{eq:asym_gamma_normalized}.  

\begin{remark}\label{rem:zero_shift}
The R-R problem can always be reduced to the case
$\omega=0$ by subtracting the same constant from the potential
and the eigenvalues. For this, set
\begin{equation*}
 c=\frac{2\omega}{\pi},\qquad
 \widehat q=q-c,\qquad
 \widehat\lambda_n=\lambda_n-c,\qquad
 \widehat\beta_n=\beta_n.
\end{equation*}
The original and shifted equations coincide when $\widehat\lambda=\lambda-c$. Hence the normalized solutions at corresponding spectral values coincide, and $h,H$ and the multipliers are unchanged. Moreover
$\widehat\omega=h+H+\frac12\int_0^\pi \widehat q(t)\,dt =0$, and
$c=\lim_{n\to\infty}(\lambda_n-n^2)$ by \eqref{eq:asym1}, so that $c$ is determined by the spectrum.  For the R-D problem, 
\begin{equation}\label{eq:mixed_zero_shift}
 c_0=\frac{2\omega_1}{\pi},\qquad
 \widehat q_0=q-c_0,\qquad
 \widehat\mu_n=\mu_n-c_0,\qquad
 \widehat\gamma_n=\gamma_n,
\end{equation}
where
$c_0=\lim_{n\to\infty}\bigl(\mu_n-(n+\frac12)^2\bigr)$.
The same computation shows that an arbitrary constant shift $q\mapsto q-c$, $\lambda_n\mapsto\lambda_n-c$ leaves $h$, $H$, $\beta_n$ and $\gamma_n$ unchanged and replaces $\omega,\omega_1$ by $\omega-\frac{\pi c}2$, $\omega_1-\frac{\pi c}2$.  
\end{remark}

Consider the following inverse problems.

\begin{prob}[Inverse problem from endpoint data]\label{prob:endpoint_data}
Given the spectral data $\{\lambda_n, \beta_n\}_{n = 0}^\infty$ from the boundary value problem $L$, reconstruct the potential $q(x)$ and the boundary parameters $h, H$.
\end{prob}
\begin{prob}[Inverse problem from derivative endpoint data]\label{prob:derivative_data}
Given the spectral data $\{\mu_n, \gamma_n\}_{n = 0}^\infty$ from the boundary value problem $L_0$, reconstruct the potential $q(x)$ and the boundary parameter $h$.
\end{prob}

The multiplier constants are related to the norming constants 
\begin{equation*}
 \alpha_n=\int_0^\pi\varphi^2(\rho_n,x)\, d x,
 \qquad
 \alpha_n^{(0)}=\int_0^\pi\varphi^2(\nu_n,x)\, d x
\end{equation*}
as follows (see \cite[Chapter~1]{FreilingYurko2001}) 
\begin{equation}\label{eq:multiplier_norming}
 \alpha_n=-\beta_n\dot\Delta(\lambda_n),
 \qquad
 \alpha_n^{(0)}=\gamma_n\dot\Delta_0(\mu_n).
\end{equation}
A dot denotes differentiation with respect to $\lambda=\rho^2$. Since the norming constants are positive, these identities imply that all zeros of $\Delta$ and $\Delta_0$ are simple and that
\[
 \beta_n\dot\Delta(\lambda_n)<0,
 \qquad
 \gamma_n\dot\Delta_0(\mu_n)>0.
\]

The spectra determine the characteristic functions through \cite[Section~1.1]{FreilingYurko2001}
\begin{align}
\Delta(\lambda) &= \pi(\lambda_0-\lambda) \prod_{n=1}^{\infty}\frac{\lambda_n-\lambda}{n^2}, \label{eq:canonical_Delta} \\
\Delta_0(\lambda) &= \prod_{n=0}^{\infty}\frac{\mu_n-\lambda}{(n+1/2)^2}. \label{eq:canonical_Delta0}
\end{align}
For $q\equiv0$ and $h=H=0$ the right-hand sides reduce to $-\rho\sin\pi\rho$ and $\cos\pi\rho$.  The product representations and \eqref{eq:multiplier_norming} show that the complete data
$\{\lambda_n,\beta_n\}$ and $\{\lambda_n,\alpha_n\}$
determine each other. Hence the characterization of the
multiplier data considered here follows from the characterization
of eigenvalues and norming constants
\cite{FreilingYurko2001,Levitan1987,Marchenko1986}.

\begin{prop}[Admissible data]\label{prop:admissible}
Let $\{\lambda_n\}$ and $\{\beta_n\}$ be real sequences.
They are the data of Problem~\ref{prob:endpoint_data}
for some real $q\in L^2(0,\pi)$ and $h,H\in\mathbb R$
if and only if the following conditions hold:
\begin{enumerate}
\item[(i)] $\lambda_0<\lambda_1<\cdots$, and
\[
 \rho_n=n+\frac{\omega}{\pi n}+\frac{\kappa_n}{n},
 \qquad \omega\in\mathbb R,\qquad \{\kappa_n\}\in\ell^2,
\]
for all sufficiently large $n$.
\item[(ii)] With $\Delta$ defined by
\eqref{eq:canonical_Delta}, the numbers $\alpha_n=-\beta_n\dot\Delta(\lambda_n)$ are positive for every $n$ and satisfy
\[
 \alpha_n=\frac\pi2+\frac{\kappa'_n}{n}, \qquad \{\kappa'_n\}\in\ell^2,
\]
for all sufficiently large $n$.
\end{enumerate}

Similarly, for Problem~\ref{prob:derivative_data}, use
$(\mu_n,\nu_n,\omega_1)$ in place of
$(\lambda_n,\rho_n,\omega)$, replace $n$ by $n+\frac12$
in the frequency asymptotics, and use
$\alpha_n^{(0)}=\gamma_n\dot\Delta_0(\mu_n)$
in condition~(ii), with $\Delta_0$ given by
\eqref{eq:canonical_Delta0}.

In each case, condition~(i) and its counterpart for $\nu_n$, guarantee the locally uniform
convergence of the products \eqref{eq:canonical_Delta} and \eqref{eq:canonical_Delta0} used in condition~(ii).
\end{prop}

\begin{proof}
Suppose first that the sequences are the data of $L(q,h,H)$.
Then \eqref{eq:canonical_Delta} gives its characteristic
function, and \eqref{eq:multiplier_norming} shows that the
numbers $\alpha_n$ are its norming constants. The stated
conditions follow from the classical asymptotic formulas
for eigenvalues and norming constants.

Conversely, suppose that the stated conditions hold.
The characterization theorem
\cite[Chapter~1]{FreilingYurko2001}
(see also \cite{Levitan1987,Marchenko1986})
provides a problem $L(q,h,H)$ with real potential
$q\in L^2(0,\pi)$ and real boundary parameters $h,H$,
whose eigenvalues and norming constants are
$\lambda_n$ and $\alpha_n$, respectively.
Its characteristic function is given by
\eqref{eq:canonical_Delta}. Hence
\eqref{eq:multiplier_norming} yields
\[
 \varphi(\rho_n,\pi)
 =-\frac{\alpha_n}{\dot\Delta(\lambda_n)}
 =\beta_n,
\]
so this problem has the prescribed multiplier data.

For the Robin--Dirichlet problem, the same argument applies
using \eqref{eq:canonical_Delta0}, the second identity in
\eqref{eq:multiplier_norming}, and the corresponding
characterization theorem
\cite{Levitan1987,Marchenko1986}.
\end{proof}

We call data satisfying Proposition~\ref{prop:admissible}
\emph{admissible}. Equivalently, they are generated by a problem
of the class considered here.

We recall two Hilbert-space facts used in the proofs.  A sequence $\{v_n\}$ in a separable Hilbert space $\mathcal H$ is a Riesz basis if it is the image of an orthonormal basis under a bounded invertible operator; equivalently, if it is complete and there are constants $0<A\le B$ with $A\sum|c_n|^2\le\|\sum c_nv_n\|^2\le B\sum|c_n|^2$ for every finite sequence $\{c_n\}$.  A Riesz basis has a unique biorthogonal system, itself a Riesz basis. Its analysis operator $u\mapsto\{\langle u,v_n\rangle\}$ is an isomorphism of $\mathcal H$ onto $\ell^2$; see \cite[Chapter~1]{Young1980}.

We shall use the following standard results (see \cite[p.~95]{FreilingYurko2001} and \cite[Theorems~1.1 and 1.2]{Harutyunyan2013}).

\begin{lem}[Bari's theorem]\label{lem:bari}
Let $\{v_n\}$ be a Riesz basis of a Hilbert space
$\mathcal H$. If $\{u_n\}$ is complete in $\mathcal H$ and
\[
 \sum_{n=0}^{\infty}
 \|u_n-v_n\|_{\mathcal H}^2<\infty,
\]
then $\{u_n\}$ is also a Riesz basis of $\mathcal H$.
\end{lem}

\begin{lem}\label{lem:subinterval}
Let $(a,b)$ be a bounded interval, let $p\in L^1(a,b)$ be real, and let $\eta,\theta\in\mathbb R$.
\begin{enumerate}
\item[(i)] Let $\{\zeta_k^2\}_{k\ge0}$ be the eigenvalues of $-y''+py=\zeta^2y$ on $(a,b)$ with $y'(a)-\eta y(a)=0$ and either $y'(b)+\theta y(b)=0$ or $y(b)=0$.  Then $\{\cos(\zeta_k(t-a))\}_{k\ge0}$ is complete in $L^2(a,b)$.
\item[(ii)] Let $\{\zeta_k^2\}_{k\ge0}$ be the eigenvalues of $-y''+py=\zeta^2y$ on $(a,b)$ with $y(a)=0$ and either $y'(b)+\theta y(b)=0$ or $y(b)=0$.  Then $\{\sin(\zeta_k(t-a))/\zeta_k\}_{k\ge0}$ is complete in $L^2(a,b)$; the zero-frequency member, if present, is $t-a$.
\end{enumerate}

\end{lem}

Finally, the standard sine- and cosine-type estimates imply that, for every
sufficiently small $\delta>0$, there are $C_\delta,R_\delta>0$ such that
\begin{align}
 |\Delta(\rho^2)|&\ge C_\delta|\rho|e^{\pi|\operatorname{Im}\rho|},
 &\operatorname{dist}(\rho,\mathbb Z)&\ge\delta,
 \label{eq:Delta_lower}\\
 |\Delta_0(\rho^2)|&\ge C_\delta e^{\pi|\operatorname{Im}\rho|},
 &\operatorname{dist}(\rho,\mathbb Z+\tfrac12)&\ge\delta,
 \label{eq:Delta0_lower}
\end{align}
whenever $|\rho|\ge R_\delta$; see
\cite[Chapter~1]{FreilingYurko2001}. We also recall the elementary bounds \cite[Section~1.1]{FreilingYurko2001}, valid for all $\rho\in\mathbb C$ and $0\le x\le\pi$ with $\tau=\operatorname{Im}\rho$,
\begin{equation}\label{eq:sol_bounds}
\begin{aligned}
 |\varphi(\rho,x)|&\le Ce^{|\tau|x}, &|\varphi'(\rho,x)|&\le C(1+|\rho|)e^{|\tau|x},\\
 |\psi(\rho,x)|&\le Ce^{|\tau|(\pi-x)},& |\psi'(\rho,x)|&\le C(1+|\rho|)e^{|\tau|(\pi-x)},\\
 |T(\rho,x)|&\le\frac{C}{1+|\rho|}e^{|\tau|(\pi-x)},& |T'(\rho,x)|&\le Ce^{|\tau|(\pi-x)}.
\end{aligned}
\end{equation}

\section{Method of solution of Problem \ref{prob:endpoint_data}}
\label{sec:endpoint-values}
In this section we use relation \eqref{eq:beta_def} to derive
a moment problem for the transmutation operator kernels. We introduce
the corresponding system of functions and prove that it
forms a Riesz basis of $L^2(0,\pi)$. We also obtain formulas for recovering the potential $q$ and
the boundary parameters $h$ and $H$.

\subsection{The Riesz basis property}

The fundamental solutions $\varphi$ and $\psi$ admit the following integral
representations, see \cite{Levitan1987,Marchenko1986,ShishkinaSitnik2020}
\begin{align}
 \varphi(\rho,x)
 &=\cos(\rho x)+\int_0^xK_L(x,t)\cos(\rho t)\,d t,
 \label{eq:integralphi}\\
 \psi(\rho,x)
 &=\cos\bigl(\rho(\pi-x)\bigr)
   +\int_x^\pi K_R(x,t)
      \cos\bigl(\rho(\pi-t)\bigr)\,d t.
 \label{eq:integralpsi}
\end{align}
The Volterra integral operators on the right side are called transmutation (or transformation) operators.
The kernels are real and continuous on the closed triangles $0\le t\le x\le\pi$ and $0\le x\le t\le\pi$, and their diagonal values $K_L(x,x)$ and $K_R(x,x)$ are
\begin{align}
 K_L(x,x)&=h+\frac12\int_0^xq(s)\,d s,
 \label{eq:KL_trace}\\
 K_R(x,x)&=H+\frac12\int_x^\pi q(s)\,d s.
 \label{eq:KR_trace}
\end{align}
For $q\in L^2(0,\pi)$ the diagonal values belong to $W^{1,2}(0,\pi)$.

Fix $x\in(0,\pi)$,  inserting \eqref{eq:integralphi} and
\eqref{eq:integralpsi} into \eqref{eq:beta_def} gives
\begin{equation}
\cos(\rho_nx)-\beta_n\cos\bigl(\rho_n(\pi-x)\bigr)
=-\int_0^xK_L(x,t)\cos(\rho_nt)\,d t +\beta_n\int_x^\pi K_R(x,t)\cos\bigl(\rho_n(\pi-t)\bigr)\,d t.
 \label{eq:matching_integral}
\end{equation}
Define, with the dependence on the fixed point $x$ omitted when no
confusion is possible,
\begin{equation}\label{eq:def_K_e}
 K(x,t)=
 \begin{cases}
  -K_L(x,t),&0<t<x,\\
  K_R(x,t),&x<t<\pi,
 \end{cases}
 \qquad
 e_n(t;x)=
 \begin{cases}
  \cos(\rho_nt),&0<t<x,\\
  \beta_n\cos\bigl(\rho_n(\pi-t)\bigr),&x<t<\pi.
 \end{cases}
\end{equation}
For fixed $x$, the restrictions of $K(x,\cdot)$ and $e_n(\cdot;x)$
to $(0,x)$ and $(x,\pi)$, given by the upper and lower lines
of \eqref{eq:def_K_e}, are called their left and right branches,
respectively.
Equation \eqref{eq:matching_integral} can be written in the form
\begin{equation}\label{eq:inner_prod}
 \langle K(x,\cdot),e_n(\cdot;x)\rangle_{L^2(0,\pi)}=E_n(x),
 \qquad
 E_n(x):=\cos(\rho_nx)
 -\beta_n\cos\bigl(\rho_n(\pi-x)\bigr).
\end{equation}
Both the functions $e_n(\cdot;x)$ and the numbers $E_n(x)$ are computable from the data $\{\lambda_n,\beta_n\}$ alone.  The cancellation of the unperturbed terms and the asymptotic expressions for $\rho_n$ and $\beta_n$ in
\eqref{eq:asym1}--\eqref{eq:asym_phi} imply
$\{E_n(x)\}\in\ell^2$ for each fixed $x$: since 	$\cos nx=(-1)^n\cos n(\pi-x)$  and 
\begin{equation}\label{cosines}
|\cos a-\cos b|\le|a-b| \qquad \text{for real} \quad a,b,
\end{equation}
we have
\begin{equation}\label{eq:En_bound}
\begin{split}
 |E_n(x)|&\le|\cos\rho_nx-\cos nx|+\bigl|\beta_n\cos\rho_n(\pi-x)-(-1)^n\cos n(\pi-x)\bigr|\\
 &\le2\pi|\rho_n-n|+|\beta_n-(-1)^n|\le\frac{C}{n},\qquad n\ge N_1,
\end{split}
\end{equation}
with $C$ independent of $x$.

We now prove that the system $\{e_n\}_{n=0}^{\infty}$
forms a Riesz basis of $L^2(0,\pi)$. We first establish
completeness.

\begin{theorem}\label{thm:completeness}
For every fixed $x\in(0,\pi)$, the system
$\{e_n(\cdot;x)\}_{n=0}^{\infty}$ defined in \eqref{eq:def_K_e} is complete
in $L^2(0,\pi)$.
\end{theorem}
\begin{proof}
Fix $x\in(0,\pi)$ and choose a real number $\eta$ outside the countable set
\[
 \left\{-\frac{\psi'(\rho_n,x)}{\psi(\rho_n,x)}:
       \psi(\rho_n,x)\ne0,\ n\ge0\right\}.
\]
Consider the entire functions of $\lambda$:
\[
 a_R(\lambda)=\psi'(\rho,x)+\eta\psi(\rho,x),\qquad
 a_L(\lambda)=\varphi'(\rho,x)+\eta\varphi(\rho,x),
 \qquad \lambda=\rho^2.
\]
The first function satisfies
\begin{equation}\label{eq:htilde_choice}
 a_R(\lambda_n)\ne0,\qquad n\ge0.
\end{equation}
The matching relation \eqref{eq:beta_def} and its derivative with respect
to $x$ give
\begin{equation}\label{eq:beta_robin_quotient}
 a_L(\lambda_n)=\beta_n a_R(\lambda_n),\qquad n\ge0.
\end{equation}

Suppose that $f\in L^2(0,\pi)$ satisfies
\begin{equation}\label{compl}
 \int_0^\pi f(t)e_n(t;x)\,dt=0,\qquad n\ge0.
\end{equation}
Following the argument of \cite[Proposition~1.8.6]{FreilingYurko2001}, define
\[
 G(\lambda;t,x)=
 \begin{cases}
 a_R(\lambda)\cos(\rho t),&0<t<x,\\
 a_L(\lambda)\cos\bigl(\rho(\pi-t)\bigr),&x<t<\pi,
 \end{cases}
 \qquad \lambda=\rho^2.
\]
For each $t$, this function is entire in $\lambda$, and it is bounded
uniformly in $t$ when $\lambda$ ranges over a compact set. Moreover,
\eqref{eq:beta_robin_quotient} gives
\[
 G(\lambda_n;t,x)=a_R(\lambda_n)e_n(t;x).
\]
Hence the numerator in
\begin{equation}\label{eq:F_quotient}
 \mathcal P(\lambda)=\frac{1}{\Delta(\lambda)}
       \int_0^\pi f(t)G(\lambda;t,x)\,dt
\end{equation}
is entire and vanishes at every $\lambda_n$, by \eqref{compl}.
Since these zeros of $\Delta$ are simple by \eqref{eq:multiplier_norming}, all singularities of the
quotient are removable. Thus $\mathcal P$ is entire.

Let $\tau=\operatorname{Im}\rho$ and choose $0<\delta<1/2$ sufficiently small
for \eqref{eq:Delta_lower} to hold. The estimates
\eqref{eq:sol_bounds}, applied with $t\le x$ on the left interval and
$\pi-t\le\pi-x$ on the right, give
\[
 |G(\rho^2;t,x)|\le C(1+|\rho|)e^{\pi|\tau|},
 \qquad 0<t<\pi.
\]
Together with \eqref{eq:Delta_lower} and the Cauchy--Schwarz inequality,
this implies
\[
 |\mathcal P(\rho^2)|\le C_\delta\left(1+\frac1{|\rho|}\right)
\]
when $\operatorname{dist}(\rho,\mathbb Z)\ge\delta$ and $|\rho|$ is
sufficiently large. The function $\rho\mapsto\mathcal P(\rho^2)$ is entire.
For every sufficiently large integer $k$ in absolute value, the boundary
of the disk $|\rho-k|<\delta$ lies in the set where this bound holds.
The maximum-modulus principle therefore extends the bound to those
disks. The remaining region is compact, so $\mathcal P$ is bounded on the
whole $\lambda$-plane and is constant by Liouville's theorem
\cite[Chapter~IV, Theorem~3.4]{Conway1978}.

To determine the constant, let $\rho$ tend to positive infinity along
the half-integers. By \eqref{eq:F_quotient},
\[
 \mathcal P(\rho^2)=\frac{a_R(\rho^2)}{\Delta(\rho^2)} \int_0^x f(t)\cos(\rho t)\,dt+\frac{a_L(\rho^2)}{\Delta(\rho^2)}\int_x^\pi f(t)\cos\bigl(\rho(\pi-t)\bigr)\,dt.
\]
Both quotients are bounded on this sequence by
\eqref{eq:sol_bounds} and \eqref{eq:Delta_lower}. The two integrals
tend to zero by the Riemann--Lebesgue lemma, since
$f\in L^2(0,\pi)\subset L^1(0,\pi)$. Consequently $\mathcal P\equiv0$, and
\begin{equation}\label{eq:orthogonality_identity_e}
 a_R(\lambda)\int_0^x f(t)\cos(\rho t)\,dt
 =-a_L(\lambda)\int_x^\pi f(t)
                \cos\bigl(\rho(\pi-t)\bigr)\,dt.
\end{equation}

The functions $a_R$ and $a_L$ have no common zero. Indeed,
\[
 \Delta(\lambda)=\psi(\rho,x)a_L(\lambda)
                    -a_R(\lambda)\varphi(\rho,x).
\]
Simultaneous vanishing would therefore give $\lambda=\lambda_n$ for
some $n$, contrary to \eqref{eq:htilde_choice}.

Consider the auxiliary problem
\begin{align}
 -y''+q(t)y&=\lambda y,\qquad x<t<\pi,\label{ec1}\\
 y'(x)+\eta y(x)&=0,\qquad y'(\pi)+Hy(\pi)=0.\label{cf1}
\end{align}
Its eigenvalues $\{(\widetilde\rho_k^{\,R})^2\}_{k\ge0}$ are precisely
the zeros of $a_R$, since $\psi$ satisfies the right boundary condition.
At each of them $a_L\ne0$, so \eqref{eq:orthogonality_identity_e} gives
\[
 \int_x^\pi f(t)\cos\bigl(\widetilde\rho_k^{\,R}(\pi-t)\bigr)\,dt=0,
 \qquad k\ge0.
\]
By the right-anchored version of Lemma~\ref{lem:subinterval}(i),
the cosine system associated with \eqref{ec1}--\eqref{cf1} is complete
in $L^2(x,\pi)$. Thus $f=0$ almost everywhere on $(x,\pi)$.

On the other subinterval, consider
\begin{align}
 -y''+q(t)y&=\lambda y,\qquad 0<t<x,\label{ec2}\\
 y'(0)-hy(0)&=0,\qquad y'(x)+\eta y(x)=0.\label{cf2}
\end{align}
Its eigenvalues $\{(\widetilde\rho_k^{\,L})^2\}_{k\ge0}$ are the zeros
of $a_L$. Since $a_R\ne0$ at those zeros,
\eqref{eq:orthogonality_identity_e} yields
\[
 \int_0^x f(t)\cos(\widetilde\rho_k^{\,L}t)\,dt=0,
 \qquad k\ge0.
\]
The cosine system of \eqref{ec2}--\eqref{cf2} is complete by
Lemma~\ref{lem:subinterval}(i), and hence $f=0$ almost everywhere on
$(0,x)$. We conclude that $f=0$ in $L^2(0,\pi)$, which proves
completeness.
\end{proof}

We turn to the comparison with the cosine basis.  The comparison
system is
\begin{equation*}
 g_n(t)=\cos(nt),\qquad n\ge0,
\end{equation*}
an orthogonal (not normalized) Riesz basis of $L^2(0,\pi)$: $\|g_0\|^2=\pi$ and $\|g_n\|^2=\pi/2$ for $n\ge1$, so the norms are bounded above and below.

\begin{theorem}\label{thm:quadratically_close}
For every fixed $x\in(0,\pi)$,
\begin{equation}\label{eq:quadratic_close_e}
 \sum_{n=0}^{\infty}
 \|e_n(\cdot;x)-g_n\|_{L^2(0,\pi)}^2<\infty,
\end{equation}
and the sum is bounded by a constant independent of $x$.
\end{theorem}

\begin{proof}
For $n\ge N_1$, the frequency $\rho_n$ is real. The  inequality \eqref{cosines} gives
\[
 |\cos(\rho_nt)-\cos(nt)|\le t|\rho_n-n|,
 \qquad 0<t<x.
\]
On $(x,\pi)$, we use $\cos(nt)=(-1)^n\cos(n(\pi-t))$ to obtain
\[
 \bigl|\beta_n\cos\bigl(\rho_n(\pi-t)\bigr)-\cos(nt)\bigr|\le |\beta_n-(-1)^n| +(\pi-t)|\rho_n-n|.
\]
Squaring and integrating on the two subintervals, we find
\[
 \|e_n-g_n\|_{L^2(0,\pi)}^2\le C\bigl(|\rho_n-n|^2+|\beta_n-(-1)^n|^2\bigr)\le \frac{C}{n^2}
      \bigl(1+|\kappa_n|^2+|\kappa_{n2}|^2\bigr),
\]
where $C$ is independent of $x$. The last sequence is summable by
\eqref{eq:asym1}--\eqref{eq:asym_phi}.
For each of the finitely many indices $n<N_1$, both branches in the
definition of $e_n$ are bounded on $[0,\pi]$. Their contribution to
the sum is therefore also bounded independently of $x$, including
zero or imaginary frequencies. This proves \eqref{eq:quadratic_close_e}.
\end{proof}

\begin{corollary}\label{cor:riesz_e}
For every fixed $x\in(0,\pi)$, the system
$\{e_n(\cdot;x)\}_{n=0}^{\infty}$ is a Riesz basis of $L^2(0,\pi)$.
\end{corollary}

\begin{proof}
Apply Lemma~\ref{lem:bari} to Theorems~\ref{thm:completeness} and
\ref{thm:quadratically_close}.
\end{proof}

\begin{ex}\label{ex:free_case}
For $q\equiv0$ and $h=H=0$ one has $K_L=K_R=0$, $\rho_n=n$ and $\beta_n=\varphi(n,\pi)=\cos n\pi=(-1)^n$.  Since $(-1)^n\cos(n(\pi-t))=\cos(nt)$, the system $\{e_n(\cdot;x)\}$ coincides with $\{g_n\}$ for every splitting point, and $E_n(x)=0$ for all $n$.
\end{ex}

\subsection{Solution of the moment problem}

Let $\{e_n^*(\cdot;x)\}$ be the unique biorthogonal basis for $\{e_n(\cdot;x)\}$, and let $0<A_x\le B_x<\infty$ be Riesz bounds of $\{e_n(\cdot;x)\}$ in the form
\begin{equation}\label{eq:frame_bounds}
 A_x\|u\|_{L^2(0,\pi)}^2
 \le \sum_{n=0}^{\infty}
 |\langle u,e_n(\cdot;x)\rangle|^2
 \le B_x\|u\|_{L^2(0,\pi)}^2,
 \qquad u\in L^2(0,\pi);
\end{equation}
then 
\begin{equation}\label{estim tail}
	\Bigl\|\sum_nc_ne_n^*(\cdot;x)\Bigr\|^2\le A_x^{-1}\sum_n|c_n|^2
\end{equation}
for every $\{c_n\}\in\ell^2$ \cite[Chapter~1]{Young1980}.

\begin{theorem}[The moment problem]\label{thm:moment_e}
Let $\{\lambda_n,\beta_n\}$ be admissible data and let $x\in(0,\pi)$ be fixed.  The moment problem
\begin{equation}\label{eq:moment_problem}
 \langle u,e_n(\cdot;x)\rangle=E_n(x),\qquad n\ge0,
\end{equation}
has exactly one solution $u\in L^2(0,\pi)$.  This solution coincides almost everywhere on $(0,\pi)$ with the function $K(x,\cdot)$ of \eqref{eq:def_K_e}, and it is given by
\begin{equation}\label{eq:series_K}
 K(x,t)=\sum_{n=0}^{\infty}E_n(x)e_n^*(t;x),
\end{equation}
where the series converges in $L^2(0,\pi)$ with respect to $t$.  Moreover, for every $N\ge N_1$,
\begin{equation}\label{eq:tail_estimate}
 \Bigl\|K(x,\cdot)-\sum_{n=0}^{N}E_n(x)e_n^*(\cdot;x)\Bigr\|_{L^2(0,\pi)}
 \le A_x^{-1/2}\Bigl(\sum_{n>N}|E_n(x)|^2\Bigr)^{1/2}\le\frac{C}{\sqrt{A_xN}},
\end{equation}
with the constant $C$ of \eqref{eq:En_bound}.
\end{theorem}

\begin{proof}
By \eqref{eq:inner_prod}, $K(x,\cdot)\in L^2(0,\pi)$ solves \eqref{eq:moment_problem}.  If $u_1,u_2$ are two solutions, $u_1-u_2$ is orthogonal to the complete system $\{e_n(\cdot;x)\}$, so $u_1=u_2$.  Since $\{e_n(\cdot;x)\}$ is a Riesz basis, every $u\in L^2(0,\pi)$ has the expansion $u=\sum_n\langle u,e_n\rangle e_n^*$, convergent in $L^2$; applied to $u=K(x,\cdot)$ this is \eqref{eq:series_K}.  The first inequality in \eqref{eq:tail_estimate} follows from \eqref{estim tail}, and the second follows from \eqref{eq:En_bound} and $\sum_{n>N}n^{-2}\le N^{-1}$.
\end{proof}

\subsection{Uniqueness and recovery formulas}

The uniqueness of Problem \ref{prob:endpoint_data} (and similarly of Problem~\ref{prob:derivative_data}) follows from the canonical
product representations, \eqref{eq:multiplier_norming},
and the classical uniqueness theorem for eigenvalues and
norming constants
\cite{FreilingYurko2001,Levitan1987,Marchenko1986}.

The one-sided diagonal values of the combined kernel $K$ are
\begin{align*}
 K_-(x)&:=K(x,x-)=-h-\frac12\int_0^xq(s)\,d s,
 \\
 K_+(x)&:=K(x,x+)=H+\frac12\int_x^\pi q(s)\,d s.
\end{align*}
Consequently,
\begin{equation}\label{eq:K_jump}
 K_+(x)-K_-(x)=\omega,
\end{equation}
and
\begin{equation}\label{eq:K_recovery}
 q(x)=-2K_-'(x)=-2K_+'(x)\quad\text{for a.e. }x,
 \qquad
 h=-K_-(0),
 \qquad
 H=K_+(\pi).
\end{equation}
The functions $K_-$ and $K_+$ belong to $W^{1,2}(0,\pi)$ and their values at
$0$ and $\pi$ are understood through their continuous extensions.
Thus the two branches in \eqref{eq:def_K_e} define a continuous
kernel across $t=x$ if and only if $\omega=0$.  Relation \eqref{eq:K_jump} is also a useful consistency check in computations, because $\omega$ is determined by the spectrum alone.

\begin{corollary}\label{cor:shifted_recovery}
Set $c=2\omega/\pi$ and let $\widehat K$ be the combined transmutation kernel of the shifted problem $L(q-c,h,H)$,
whose spectral data are $\{\lambda_n-c,\beta_n\}$,
as in Remark~\ref{rem:zero_shift}.  Its two one-sided diagonal values coincide and
\begin{equation}\label{eq:shifted_recovery}
 q(x)=-2\frac{d}{dx}\widehat K(x,x)+\frac{2\omega}{\pi},
 \qquad
 h=-\widehat K(0,0),
 \qquad
 H=\widehat K(\pi,\pi).
\end{equation}
If the original data already satisfy $\omega=0$, no shift is needed.
\end{corollary}

\begin{proof}
By Remark~\ref{rem:zero_shift} the shifted problem has the same multipliers, the same $h,H$ and $\widehat\omega=0$, so \eqref{eq:K_jump} gives $\widehat K_+=\widehat K_-$, and \eqref{eq:K_recovery} for the potential $q-c$ gives $q-c=-2\frac{d}{dx}\widehat K(x,x)$.
\end{proof}

\section{Method of solution of Problem \ref{prob:derivative_data}}
\label{sec:endpoint-derivatives}
For the derivative data, we use the right-normalized solution $T$ and equations (\ref{eq:gamma_def}).

The solution $T$ satisfying \eqref{eq:T_data} admits the representation
\begin{equation}\label{eq:integralT}
 T(\rho,x)=\frac{\sin\bigl(\rho(x-\pi)\bigr)}{\rho}
 +\int_x^\pi S_R(x,t)\frac{\sin\bigl(\rho(t-\pi)\bigr)}{\rho}\,d t,
\end{equation}
where the kernel $S_R$ is real and continuous on $0\le x\le t\le\pi$, and 
\begin{equation*}
 S_R(x,x)=\frac12\int_x^\pi q(s)\,d s,\qquad S_R(x,\pi)=0,
\end{equation*}
see \cite{Levitan1987,Marchenko1986}. Substituting \eqref{eq:integralphi} and \eqref{eq:integralT} into
\eqref{eq:gamma_def} gives
\begin{align*}
 \cos(\nu_nx)
 -\gamma_n\frac{\sin\bigl(\nu_n(x-\pi)\bigr)}{\nu_n}=-\int_0^xK_L(x,t)\cos(\nu_nt)\,d t
 +\gamma_n\int_x^\pi S_R(x,t)
       \frac{\sin\bigl(\nu_n(t-\pi)\bigr)}{\nu_n}\,d t.
\end{align*}
For fixed $x\in(0,\pi)$, define
\begin{equation}\label{eq:def_S_f}
 S(x,t)=
 \begin{cases}
  -K_L(x,t),&0<t<x,\\
  S_R(x,t),&x<t<\pi,
 \end{cases}
 \qquad
 f_n(t;x)=
 \begin{cases}
  \cos(\nu_nt),&0<t<x,\\[1mm]
  \displaystyle
  \gamma_n\frac{\sin\bigl(\nu_n(t-\pi)\bigr)}{\nu_n},&x<t<\pi.
 \end{cases}
\end{equation}
Then
\begin{equation*}
 \langle S(x,\cdot),f_n(\cdot;x)\rangle_{L^2(0,\pi)}=F_n(x),
 \qquad
 F_n(x)=\cos(\nu_nx)
 -\gamma_n\frac{\sin\bigl(\nu_n(x-\pi)\bigr)}{\nu_n}.
\end{equation*}
Again both $f_n(\cdot;x)$ and $F_n(x)$ are computable from the data $\{\mu_n,\gamma_n\}$. Using the identity
\begin{equation}\label{eq:half_integer_identity}
 (-1)^{n+1}
 \sin\left(\left(n+\frac12\right)(t-\pi)\right)
 =\cos\left(\left(n+\frac12\right)t\right),\qquad n\ge0,
\end{equation}
relations \eqref{eq:asym1} and \eqref{eq:asym_gamma_normalized} imply
\begin{equation}\label{eq:Fn_bound}
 |F_n(x)|\le2\pi\Bigl|\nu_n-\bigl(n+\tfrac12\bigr)\Bigr|+\Bigl|\frac{\gamma_n}{\nu_n}-(-1)^{n+1}\Bigr|\le\frac{C}{n},\qquad n\ge N_1,
\end{equation}
with $C$ independent of $x$, so that $\{F_n(x)\}\in\ell^2$ for each fixed $x$.

\begin{theorem}\label{thm:completeness_f}
For every fixed $x\in(0,\pi)$, the system
$\{f_n(\cdot;x)\}_{n=0}^{\infty}$ is complete in $L^2(0,\pi)$.
\end{theorem}

\begin{proof}
We follow the proof of Theorem~\ref{thm:completeness}, replacing
$\psi$ by $T$, the data $\{\lambda_n,\beta_n\}$ by
$\{\mu_n,\gamma_n\}$, and $\Delta$ by $\Delta_0$.
The right-hand trigonometric factor is now
$\sin(\rho(t-\pi))/\rho$.

The estimates \eqref{eq:sol_bounds} and \eqref{eq:Delta0_lower}
show, as before, that the corresponding entire quotient is bounded
and hence constant. Taking $\rho$ to positive infinity along the
integers and applying the Riemann--Lebesgue lemma shows that this
constant is zero.

The auxiliary problem on $(x,\pi)$ now has a Dirichlet condition
at $\pi$, so Lemma~\ref{lem:subinterval}(ii) gives vanishing on this subinterval.
The auxiliary problem on $(0,x)$ is unchanged, and
Lemma~\ref{lem:subinterval}(i) gives vanishing there.
Thus the system is complete.
\end{proof}

Consider the following comparison system
\begin{equation*}
 d_n(t)=\cos\left(\left(n+\frac12\right)t\right),
 \qquad n\ge0,
\end{equation*}
an orthogonal Riesz basis of $L^2(0,\pi)$; all its members have norm $\sqrt{\pi/2}$.

\begin{theorem}\label{thm:quadratically_close_f}
For every fixed $x\in(0,\pi)$,
\begin{equation*}
 \sum_{n=0}^{\infty}
 \|f_n(\cdot;x)-d_n\|_{L^2(0,\pi)}^2<\infty,
\end{equation*}
and the sum is bounded by a constant independent of $x$.
\end{theorem}

\begin{proof}
Using \eqref{eq:half_integer_identity}, the estimates in the proof
of Theorem~\ref{thm:quadratically_close} give
\[
 \|f_n-d_n\|_{L^2(0,\pi)}^2 \le C\left(\left|\nu_n-n-\tfrac12\right|^2+\left|\frac{\gamma_n}{\nu_n}-(-1)^{n+1}\right|^2\right),\qquad n\ge N_1,
\]
where $C$ is independent of $x$.
The right-hand side is summable by \eqref{eq:asym1} and
\eqref{eq:asym_gamma_normalized}.
The finitely many remaining terms contribute a bound independent
of $x$.
\end{proof}

\begin{corollary}\label{cor:riesz_f}
For every fixed $x\in(0,\pi)$, the system
$\{f_n(\cdot;x)\}_{n=0}^{\infty}$ is a Riesz basis of $L^2(0,\pi)$.
\end{corollary}

\begin{proof}
Apply Lemma~\ref{lem:bari} to Theorems~\ref{thm:completeness_f} and
\ref{thm:quadratically_close_f}.
\end{proof}

\begin{ex}\label{ex:free_case_f}
For $q\equiv0$ and $h=0$ we have $\nu_n=n+\frac12$, $T(\rho,x)=\sin(\rho(x-\pi))/\rho$ and $\gamma_n=\varphi'(\nu_n,\pi)=-\nu_n\sin(\nu_n\pi)=(-1)^{n+1}(n+\frac12)$.  By \eqref{eq:half_integer_identity}, $f_n(\cdot;x)=d_n$ for every $x$, and $F_n(x)=0$.
\end{ex}

Let $\{f_n^*(\cdot;x)\}$ denote the biorthogonal basis and let $0<A^{(0)}_x\le B^{(0)}_x$ be Riesz bounds of $\{f_n(\cdot;x)\}$ in the sense of \eqref{eq:frame_bounds}. One can obtain the moment problem and proceed as in the
Robin--Robin case. We present the corresponding results.

\begin{theorem}[The moment problem]\label{thm:moment_f}
Let $\{\mu_n,\gamma_n\}$ be admissible data and let $x\in(0,\pi)$ be fixed.  The moment problem $\langle u,f_n(\cdot;x)\rangle=F_n(x)$, $n\ge0$, has exactly one solution $u\in L^2(0,\pi)$.  It coincides almost everywhere with the function $S(x,\cdot)$ of \eqref{eq:def_S_f}, and $S(x,\cdot)$ is
therefore recovered as
\begin{equation}\label{eq:series_S}
 S(x,t)=\sum_{n=0}^{\infty}F_n(x)f_n^*(t;x),
\end{equation}
where the series converges in $L^2(0,\pi)$ with respect to $t$, with the residual estimate 
\[
 \bigl\|S(x,\cdot)-\sum_{n\le N}F_n(x)f_n^*(\cdot;x)\bigr\|\le \frac{C}{\sqrt{A^{(0)}_xN}} \qquad \text{for }N\ge N_1,
\]
where $C$ is the constant of \eqref{eq:Fn_bound}.
\end{theorem}

The solutions $\varphi$ and $T$ can be recovered from the
combined kernel $S$ by the formulas
\begin{align*}
 \varphi(\rho,x)
 &=\cos(\rho x)-\int_0^x S(x,t)\cos(\rho t)\,dt,\\
 T(\rho,x)
 &=\frac{\sin\bigl(\rho(x-\pi)\bigr)}{\rho}
   +\int_x^\pi S(x,t)
       \frac{\sin\bigl(\rho(t-\pi)\bigr)}{\rho}\,dt,
\end{align*}
valid for all $\rho\in\mathbb C$.

The one-sided values of $S$ on the diagonal are
\begin{align*}
 S_-(x)&:=S(x,x-)=-h-\frac12\int_0^x q(s)\,ds,\\
 S_+(x)&:=S(x,x+)=\frac12\int_x^\pi q(s)\,ds.
\end{align*}
These functions are absolutely continuous on $[0,\pi]$.
Consequently,
\[
 S_+(x)-S_-(x)=\omega_1,
\]
and
\[
 q(x)=-2S_-'(x)=-2S_+'(x)
 \quad\text{for a.e. }x,
 \qquad h=-S_-(0).
\]
Note that $S$ is continuous across $t=x$ if and only if
$\omega_1=0$.

Let $\widehat S$ be the combined kernel of the shifted
problem $L_0(q-2\omega_1/\pi,h)$, as in
\eqref{eq:mixed_zero_shift}.
The values of its two branches on the diagonal coincide,
and
\[
 q(x)=-2\frac{d}{dx}\widehat S(x,x)
       +\frac{2\omega_1}{\pi}
 \quad\text{for a.e. }x,
 \qquad h=-\widehat S(0,0).
\]

\section{Finite-dimensional approximations}
\label{sec:finite_projections}
In this section we consider two approaches to
the approximate solution of
Problems~\ref{prob:endpoint_data} and~\ref{prob:derivative_data}
from a finite set of eigenvalues and the corresponding
multiplier constants.

The first $N+1$ spectral pairs determine $N+1$ equations
of the moment problem. These equations determine the
orthogonal projection of the kernel onto the span of the
corresponding Riesz basis functions, but leave the component
orthogonal to this span undetermined. A natural first
approach is therefore to seek an approximation in this span
and require it to satisfy the available moment equations.
The resulting approximation is the orthogonal projection of the combined kernel onto this span.
We prove an asymptotic formula for the error of these projections
(Proposition~\ref{prop:projection_error}).
It shows that the $L^2(0,\pi)$ error generally decreases
only as $N^{-1/2}$, even when $\omega=0$
(or $\omega_1=0$ in the R-D problem).
The one-sided values on the diagonal need
not converge to those of the kernel. We show, however, that their mean converges, and estimate its error
in Proposition~\ref{prop:diagonal_mean}. The example in
Appendix~\ref{app:counterexample} shows that the $O(N^{-1})$ estimate cannot in general be improved, and that neither differentiating the means nor applying the quotient formula 
necessarily yields a convergent approximation to the potential, even for analytic potentials. Thus, this natural approach does not lead to an efficient numerical method.

We then consider another approximation, using separate
Legendre expansions for the two kernel branches on their
respective subintervals. The coefficients are determined
from finitely many moment equations by least squares.
Systems of this form were obtained in
\cite{KKC2022,Krv2024,Kravchenko2025,KravchenkoTorbaVatulyan2025}
using the relations between eigenfunctions normalized at opposite
endpoints. Here we obtain them from the moment equations of
Sections~\ref{sec:endpoint-values} and~\ref{sec:endpoint-derivatives}.

The piecewise Legendre approximation is proposed as one
possible way of solving the finite moment equations.
Its convergence and stability with respect to perturbations
of the spectral data, as well as suitable rules for choosing
the approximation parameters, require further investigation.
An implementation of both approximations and numerical
examples are presented in Section~\ref{sec:numerics}.

\subsection{Approximation by orthogonal projections onto the span of the first Riesz basis functions}
\label{subsec:literal}

Let us fix $x\in(0,\pi)$ and write $\|\cdot\|_2=\|\cdot\|_{L^2(0,\pi)}$.
Suppose that the first $N+1$ eigenvalues and the corresponding
multiplier constants $\{\lambda_n,\beta_n\}_{n=0}^{N}$
are known. These data determine the first $N+1$ equations of the
moment problem. The scalar products in these equations
remain unchanged if we add to $K(x,\cdot)$ any function
orthogonal to $e_0,\ldots,e_N$. Thus the equations determine
only the orthogonal projection of the kernel onto the span
of these functions.

We take this projection as our first approximation and write
\[
 u_N(x,\cdot)=\sum_{m=0}^{N}c_m(x)e_m(\cdot;x),
\]
with the coefficients chosen to satisfy the orthogonality conditions
\[
\langle K(x,\cdot)-u_N(x,\cdot),e_n(\cdot;x)\rangle=0.
\]
Since $\langle K(x,\cdot),e_n(\cdot;x)\rangle=E_n(x)$, the coefficients satisfy the following linear system of equations,
\begin{equation}\label{eq:finite_projection_system}
 \sum_{m=0}^{N}c_m(x)\langle e_m(\cdot;x),e_n(\cdot;x)\rangle=E_n(x), \qquad 0\le n\le N.
\end{equation}
The resulting linear system has a unique solution due to the linear independence of $e_0,\ldots,e_N$.
The completeness of the full system then gives $\|K(x,\cdot)-u_N(x,\cdot)\|_2\to0$ as $N\to\infty$.

In matrix form, \eqref{eq:finite_projection_system} reads $G(x)c(x)=E(x)$, where $G_{nm}(x)=\langle e_m(\cdot;x),e_n(\cdot;x)\rangle$. 
In general, the matrix $G(x)$ need not have many zero entries, so
methods for sparse linear systems offer no advantage.
Solving this system by Gaussian elimination requires
$O(N^3)$ arithmetic operations and $O(N^2)$ memory.
Since $G(x)$ depends on $x$, solving the system separately
at each of the $M-1$ grid points requires
$O(MN^3)$ arithmetic operations. The computational cost therefore grows as the cube of
the number of spectral pairs, making it expensive to include many additional pairs obtained, for example,
by asymptotic completion.

We next study the rate of convergence of the kernel
projections. The following proposition gives asymptotic
formulas for their errors in both inverse problems.
We prove it in Appendix~\ref{app:projection_error}.

\begin{prop}\label{prop:projection_error}
Fix $x\in(0,\pi)$.  Let $u_N$ be the orthogonal projection of
$K(x,\cdot)$ onto 

\noindent $\operatorname{span}\{e_0(\cdot;x),\ldots,e_N(\cdot;x)\}$.
Then
\[
 \lim_{N\to\infty}N\|K(x,\cdot)-u_N(x,\cdot)\|_2^2
 =\frac{\bigl(\omega+\|K(x,\cdot)\|_2^2\bigr)^2}{\pi}.
\]
For the R-D problem, let $u_N^{(0)}$ be the orthogonal projection of
$S(x,\cdot)$ onto the span of the first $N+1$ functions $f_n(\cdot;x)$.
Then
\[
 \lim_{N\to\infty}N\|S(x,\cdot)-u_N^{(0)}(x,\cdot)\|_2^2
 =\frac{\bigl(\omega_1+\|S(x,\cdot)\|_2^2\bigr)^2}{\pi}.
\]
\end{prop}

Consequently, the norm error has order $N^{-1/2}$ when the corresponding
quantity in parentheses is nonzero.

The recovery formulas \eqref{eq:K_recovery} involve the
one-sided values of the kernel on the diagonal.
Convergence in $L^2(0,\pi)$ does not imply convergence
of these values. Indeed, the jump of $e_m(\cdot;x)$ at
$t=x$ is $-E_m(x)$, so the moment equations give
\begin{equation}\label{eq:finite_projection_jump}
 \begin{split}
 u_N(x,x+)-u_N(x,x-)
 &=-\sum_{m=0}^{N}c_m(x)E_m(x)=-\sum_{m=0}^{N}c_m(x)
       \langle u_N(x,\cdot),e_m(\cdot;x)\rangle\\
 &=-\left\langle u_N(x,\cdot),\sum_{m=0}^{N}c_m(x)e_m(\cdot;x)\right\rangle= -\|u_N(x,\cdot)\|_2^2.
 \end{split}
\end{equation}
Since $u_N(x,\cdot)\to K(x,\cdot)$ in $L^2(0,\pi)$,
the jumps of the projections tend to
$-\|K(x,\cdot)\|_2^2$. The jump of $K$, however, is
$\omega$, by \eqref{eq:K_jump}.
Unless
\[
 \omega=-\|K(x,\cdot)\|_2^2,
\]
the two one-sided values of $u_N$ cannot both converge
to the corresponding values of $K$.
In particular, when $\omega=0$, the kernel is continuous
at $t=x$, but the jumps of its projections tend to a
nonzero limit whenever $K(x,\cdot)\ne0$.

Although the individual one-sided diagonal values of $u_N$
generally do not converge to those of $K$, their mean
does converge to the mean of the two kernel values.
More precisely, define
\[
 A(x)=\frac{K_-(x)+K_+(x)}2,\qquad
 A_N(x)=\frac{u_N(x,x-)+u_N(x,x+)}2.
\]
The following proposition gives this convergence and its rate. It is
proved together with Proposition~\ref{prop:projection_error} in
Appendix~\ref{app:projection_error}.

\begin{prop}\label{prop:diagonal_mean}
For every fixed $x\in(0,\pi)$,
\begin{equation}\label{eq:projection_mean_rate}
 A_N(x)-A(x)=o(N^{-1/2})
 \qquad(N\to\infty).
\end{equation}
If, in addition, $q\in H^1(0,\pi)$, then
\begin{equation}\label{eq:projection_mean_rate_H1}
 A_N(x)-A(x)=O_x(N^{-1}).
\end{equation}

For the R-D problem, the same conclusions hold for the means of
$u_N^{(0)}$ and $S$.
\end{prop}

The estimate \eqref{eq:projection_mean_rate_H1} cannot be improved in general,
even for analytic potentials. In Appendix~\ref{app:counterexample}, we discuss a Robin--Robin
problem for which the error at $x=\pi/2$ is asymptotic to a nonzero multiple of $N^{-1}$.

Thus, averaging the two values removes the error caused by their incorrect
limiting jump. Since the jump of the kernel is known from the spectral
data, the mean $A_N$  gives convergent approximations
to both values of the kernel on the diagonal. In terms of the mean,
the recovery formulas are
\begin{equation}\label{eq:mean_recovery}
 q(x)=-2A'(x)\quad\hbox{for a.e. }x,\qquad
 h=\frac\omega2-A(0),\qquad H=A(\pi)+\frac\omega2.
\end{equation}
Here the endpoint values of $A$ are well defined because $A$ is given
by integrals of $q$. For the R-D problem the same formulas
apply with the mean of $S_-,S_+$ and $\omega_1$; only $h$ is recovered.

\begin{remark}\label{rem:mean_differentiation}
The estimates in Proposition~\ref{prop:diagonal_mean} do not imply
that differentiating the finite means with respect to the variable $x$ yields a convergent
approximation to the potential. For the analytic example in Appendix~\ref{app:counterexample},
the sequence $\{-2A_N'(\pi/2)\}$ does not converge. Moreover,
$-2A_N'$ does not converge to $q$ in $L^2(I)$ for any closed
interval $I\subset(0,\pi)$ of positive length.
Therefore, in general, numerical recovery of the potential from
the projected means requires some smoothing before differentiation.
In Section~\ref{sec:numerics}, we interpolate the computed means
on a coarse mesh before differentiating.
\end{remark}

We can also use the projections to approximate the
solution at spectral parameter zero. Let $\Phi$ be the
left-normalized solution at zero of the shifted problem
$L(q-\lambda_0,h,H)$. Here $K$ and $u_N$ denote the combined
kernel and its orthogonal projections for this shifted
problem. The transmutation representation gives
\[
 \Phi(x)=1-\int_0^x K(x,t)\,dt.
\]
We therefore set
\[
 \Phi_N(x)=1-\int_0^x u_N(x,t)\,dt.
\]
By the Cauchy--Schwarz inequality,
\begin{equation}\label{eq:phi_recovery_numerical}
 |\Phi_N(x)-\Phi(x)|
 \le \sqrt{x}\,
       \|u_N(x,\cdot)-K(x,\cdot)\|_2.
\end{equation}
Hence $\Phi_N(x)\to\Phi(x)$ for each fixed $x$.

Since $\Phi$ is the first eigenfunction of the shifted
R-R problem, it has no zeros on $[0,\pi]$.
The potential and boundary parameters can be recovered from
\begin{equation}\label{eq:derivative_recovery}
 q(x)=\lambda_0+\frac{\Phi''(x)}{\Phi(x)}
 \quad\text{for a.e. }x,\qquad
 h=\Phi'(0),\qquad
 H=-\frac{\Phi'(\pi)}{\Phi(\pi)}.
\end{equation}
For the R-D problem, the same construction applies
with the shifted problem $L_0(q-\mu_0,h)$, its kernel $S$,
and the projections $u_N^{(0)}$. The formulas for $q$
and $h$ remain valid with $\mu_0$ in place of $\lambda_0$.
In this case $\Phi$ has no zeros on $[0,\pi)$, but
$\Phi(\pi)=0$.

The estimate \eqref{eq:phi_recovery_numerical} controls
the values of $\Phi_N$, but not the derivatives needed
to recover the potential and boundary parameters. The quotient formula \eqref{eq:derivative_recovery}
need not yield a convergent approximation
to the potential, even for an analytic potential; see
Appendix~\ref{app:counterexample}.
In the numerical computations, we interpolate these values
before differentiating. For the R-D problem, the quotient
is evaluated away from $\pi$.

Thus convergence of projected kernel means or integrated
projections does not by itself provide the derivative control
needed for potential recovery. We next discuss another approach to the approximate solution
of the finite system of moment equations, using separate orthogonal
Legendre bases on the two subintervals. The numerical comparisons
below indicate substantially faster convergence for this approach
in the examples considered.

\subsection{Piecewise Legendre approximation}
\label{subsec:lsq}

For each fixed $x\in(0,\pi)$, the left and right branches
of the combined kernel belong to $H^1(0,x)$ and
$H^1(x,\pi)$, respectively, since $q\in L^2(0,\pi)$.
More generally, if $q\in H^s(0,\pi)$ for an integer
$s\ge1$, these branches belong to $H^{s+1}(0,x)$ and
$H^{s+1}(x,\pi)$, respectively, see \cite{Levitan1987,Marchenko1986}.

The combined kernel may have a jump at $t=x$.
Even for smooth potentials, a spectral shift that removes
this jump need not make the first derivatives of the
two branches agree there. Separate expansions preserve the regularity on each
subinterval. We therefore propose using
two separate Legendre expansions:
\begin{equation}\label{eq:KN_ansatz}
 K_N(x,t)=
 \begin{cases}
 \displaystyle
  \sum_{k=0}^{m_L}\frac{a_k}{x}
  P_{2k}\!\left(\frac{t}{x}\right),&0<t<x,\\[3mm]
 \displaystyle
  \sum_{k=0}^{m_R}\frac{b_k}{\pi-x}
  P_{2k}\!\left(\frac{\pi-t}{\pi-x}\right),&x<t<\pi.
 \end{cases}
\end{equation}
The coefficients are found by the least squares method from
\begin{equation}\label{eq:lsq_system}
 \bigl\langle K_N(x,\cdot),e_n(\cdot;x)\bigr\rangle=E_n(x),
 \qquad 0\leq n\leq N.
\end{equation}

The regularity stated above gives stronger decay estimates
for the Fourier--Legendre coefficients of each kernel
branch when $q$ has more derivatives.

The matrix entries can be expressed in terms of spherical
Bessel functions. Using \cite[Eq.~10.54.2]{DLMF}, we obtain
\[
 \int_0^x P_{2k}\!\left(\frac{t}{x}\right)\cos(\rho t)\,dt =(-1)^k x\,j_{2k}(\rho x).
\]
Here $j_n$ denotes the spherical Bessel function,
\[
 j_n(z)=\sqrt{\frac{\pi}{2z}}J_{n+1/2}(z), \qquad n=0,1,\ldots,
\]
where $J_\nu$ is the Bessel function of the first kind. Then \eqref{eq:lsq_system} becomes
\begin{equation}\label{eq:lsq_bessel}
 \sum_{k=0}^{m_L}(-1)^k a_k j_{2k}(\rho_nx)
 +\beta_n\sum_{k=0}^{m_R}(-1)^k b_k
  j_{2k}\bigl(\rho_n(\pi-x)\bigr)=E_n(x),
 \qquad 0\leq n\leq N.
\end{equation}
With a different sign convention for the left kernel, this system appears in \cite[Eq.~(3.11)]{Krv2024}, see also \cite[Eq.~(30)]{Kravchenko2025}.

When $2k$ is large compared with $\rho_Nx$, the factors
$j_{2k}(\rho_nx)$ are small for all available indices
$0\le n\le N$. Changes in the coefficient $a_k$ then
have little effect on the moment equations.
The same observation applies to $b_k$ when $2k$ is
large compared with $\rho_N(\pi-x)$.
This motivates choosing the polynomial degrees separately
at each splitting point $x$.

For the derivative data we use the same even expansion on $(0,x)$ and odd
polynomials on $(x,\pi)$,
\begin{equation*}
 S_N(x,t)=
 \begin{cases}
 \displaystyle
  \sum_{k=0}^{m_L}\frac{a_k}{x}
  P_{2k}\!\left(\frac{t}{x}\right),&0<t<x,\\[3mm]
 \displaystyle
  \sum_{k=0}^{m_R}\frac{b_k}{\pi-x}
  P_{2k+1}\!\left(\frac{\pi-t}{\pi-x}\right),&x<t<\pi,
 \end{cases}
\end{equation*}
because $S_R(x,\pi)=0$.  Since $\int_0^x P_{2k+1}(s/x)\sin(\nu s)\,ds=(-1)^k x j_{2k+1}(\nu x)$,
the system is
\[
 \sum_{k=0}^{m_L}(-1)^k a_k j_{2k}(\nu_nx)
 -\frac{\gamma_n}{\nu_n}\sum_{k=0}^{m_R}(-1)^k b_k
  j_{2k+1}\bigl(\nu_n(\pi-x)\bigr)=F_n(x),
 \qquad 0\leq n\leq N,
\]
where for $\nu_0=0$ each product $\gamma_0j_{2k+1}(\nu_0(\pi-x))/\nu_0$ is
replaced by its limit. For the Neumann--Dirichlet case, see \cite[Eq.~(24)]{KKC2022}. The Robin--Dirichlet system is given in \cite[Section~5, Step~5]{KravchenkoTorbaVatulyan2025}.

Since $P_k(1)=1$,the expansion \eqref{eq:KN_ansatz} gives the diagonal values
\begin{equation}\label{eq:traces_from_coeff}
 K_N(x,x-)=\frac1x\sum_{k=0}^{m_L}a_k,
 \qquad
 K_N(x,x+)=\frac1{\pi-x}\sum_{k=0}^{m_R}b_k.
\end{equation}
One can use these diagonal values to recover the
potential by differentiation with respect to $x$,
according to \eqref{eq:K_recovery}, and adding back the
constant subtracted from the spectrum.
The numerical details are described below.

Since $P_0=1$ and the remaining polynomials in the
left-branch expansion are orthogonal to $P_0$, we have
\[
 \int_0^x K_N(x,t)\,dt=a_0(x).
\]
Hence the approximation to the solution at spectral
parameter zero is obtained directly from the first
coefficient:
\[
 \Phi_N(x)=1-a_0(x).
\]
We can therefore apply the recovery procedure from \eqref{eq:derivative_recovery}, which reconstructs the
potential and the boundary constants from $\Phi$ and hence directly from the first coefficient $a_0$.

\section{Numerical implementation and examples}
\label{sec:numerics}

In this section we describe the implementation of the two
approximations considered in the preceding section and
illustrate their use in recovering the potential and the
boundary parameters from finitely many eigenvalues and
multiplier constants. We first describe the asymptotic
completion of the given data and then present the
computational procedure and numerical examples.

We assume that the spectral pairs $(\lambda_n,\beta_n)$
for the R-R problem, or $(\mu_n,\gamma_n)$
for the R-D problem, are given for $0\le n\le N$.

For the orthogonal projection approximation, we recover
the potential either from the mean of the one-sided
diagonal values or from the left-normalized solution
at spectral parameter zero. For the piecewise Legendre
approximation, we compare recovery from the separate
diagonal values (the \emph{diagonal formula}) with recovery
from the same solution (equation \eqref{eq:derivative_recovery}).
In each approach, the two recovery formulas use the same
computed kernel coefficients.

The computations provide a proof of concept for the proposed
Legendre approximation and a comparison with the orthogonal
projection approximation. We consider a smooth potential
and a potential with corners, using computed spectral data. We examine the effect of the number
of given spectral pairs and of asymptotic completion,
and report the reconstruction errors and computational cost.

\subsection{Asymptotic completion of the data}
\label{subsec:completion}

We assume that $N\ge2N_1$. Choose $N'\geq N$. We keep the given eigenvalues and multiplier 
constants with indices $0\leq n\leq N$ and estimate additional pairs with
$N<n\le N'$ by extrapolating the fitted asymptotic
expansions.

We call this procedure asymptotic completion (another possibility to expand the set of spectral data by their approximate values is the spectrum completion proposed in \cite{Kravchenko2023}). The moment equations are then used for $0\le n\le N'$;
the choice $N'=N$ in the following numerical examples means that no additional pairs are introduced.
In the examples below, completion improves the conditioning of the
linear systems and substantially reduces the reconstruction errors.

If $q\in W_2^s(0,\pi)=H^s(0,\pi)$, where $s\ge1$ is an
integer, then
\begin{equation}\label{eq:tail_expansion}
 \begin{aligned}
 \rho_n&=n+\sum_{k=1}^{\lfloor(s+2)/2\rfloor}
                    \frac{c_k}{n^{2k-1}}
                 +\frac{r_n}{n^{s+1}},\\
 (-1)^n\beta_n&=1+\sum_{k=1}^{\lfloor(s+1)/2\rfloor}
                    \frac{d_k}{n^{2k}}
                 +\frac{z_n}{n^{s+1}},
 \qquad \{r_n\},\{z_n\}\in\ell^2,
 \qquad c_1=\frac{\omega}{\pi}.
 \end{aligned}
\end{equation}
The eigenvalue and norming-constant expansions are given in
\cite[Remark~1.1.1]{Yurko2007}, see also \cite[Section~3.3]{KravchenkoTorba2021}.
The multiplier expansion follows from
\[
 (-1)^n\beta_n=\sqrt{\frac{\alpha_n}{\alpha_n^R}},
 \qquad
 \alpha_n^R=\int_0^\pi\psi^2(\rho_n,t)\,dt,
\]
where $\alpha_n^R$ is the norming constant of the reflected
problem. The sign is fixed by $(-1)^n\beta_n>0$.

For the R-D problem, under the same assumption
$q\in H^s(0,\pi)$, denote $k_n=n+\frac12$.
The corresponding expansions are
\begin{equation}\label{eq:tail_expansion_mixed}
 \begin{aligned}
 \nu_n
 &=k_n+\sum_{j=1}^{\lfloor(s+2)/2\rfloor}
           \frac{c_j^{(0)}}{k_n^{2j-1}}
       +\frac{r_n^{(0)}}{k_n^{s+1}},\\
 (-1)^{n+1}\frac{\gamma_n}{\nu_n}
 &=1+\sum_{j=1}^{\lfloor(s+1)/2\rfloor}
           \frac{d_j^{(0)}}{k_n^{2j}}
       +\frac{z_n^{(0)}}{k_n^{s+1}},
 \end{aligned}
\end{equation}
where
\[
 \{r_n^{(0)}\},\{z_n^{(0)}\}\in\ell^2,
 \qquad c_1^{(0)}=\frac{\omega_1}{\pi}.
\]
The identity $\varphi(\nu_n,t)=\gamma_nT(\nu_n,t)$ also gives
\begin{equation}\label{eq:mixed_multiplier_norming}
 \gamma_n^2=
 \frac{\alpha_n^{(0)}}{\displaystyle\int_0^\pi T(\nu_n,t)^2\,dt}.
\end{equation}
These formulas are consequences of the classical asymptotic
expansions for eigenvalues and norming constants for separated
boundary conditions, see \cite[Remarks~1.1.1 and~1.1.2]{Yurko2007}.

If $q\in C^\infty[0,\pi]$, both
\eqref{eq:tail_expansion} and
\eqref{eq:tail_expansion_mixed} can be written to any
finite order.

We apply the least squares fit to the frequency and multiplier series separately on
$\lceil(N+1)/2\rceil\leq n\leq N$.  Below, $c_k,d_k$ denote the fitted
coefficients. 

In the following numerical examples, the reported computations used an empirical selection
rule: starting with $r=3$, decrease $r$ if the last term does not halve
the sum of absolute residuals, or if $|c_r|\geq10|c_1|$ (respectively
$|d_r|\geq10|d_1|$); $r=1$ is always accepted. The frequency and
multiplier fits may retain different numbers of terms.
The coefficient-ratio test should be omitted when the leading
coefficient vanishes or is very small; in that case selection should
use the residual comparison alone.

We estimate $\omega$ by $\pi c_1$ and evaluate the fitted series for $N<n\leq N'$; 
for the R-D data this estimates $\omega_1$.  The signs $(-1)^n\beta_n>0$ and
$(-1)^{n+1}\gamma_n>0$ provide a check of the appended pairs.

\subsection{Computational procedure}
\label{subsec:algorithm}

For the numerical reconstruction, we first subtract the lowest
eigenvalue from each spectrum. In what follows, we use the same
notation $\rho_n$ and $\nu_n$ for the shifted frequencies:
\[
 \rho_n=\sqrt{\lambda_n-\lambda_0},\qquad
 \nu_n=\sqrt{\mu_n-\mu_0}.
\]
Here $\lambda_n$ and $\mu_n$ are the eigenvalues of the original
problems. By Remark~\ref{rem:zero_shift}, the corresponding
potentials are $q-\lambda_0$ and $q-\mu_0$, while the multipliers
and boundary parameters remain unchanged.
Below, the kernels, their approximations, and the invariants
$\omega,\omega_1$ correspond to the shifted problems,
whereas $q$ denotes the original potential.
We add the subtracted eigenvalue back when recovering the potential.
The lowest eigenvalue of each shifted problem is zero, so the
solution $\Phi$ used in the recovery formula is its first eigenfunction.

We fit the asymptotic coefficients using the shifted frequencies
and the unchanged multipliers, as described in
Subsection~\ref{subsec:completion}. When additional pairs are
required, we use the fitted series to complete the data.
The leading coefficient is also fitted when $N'=N$, since it
is used to estimate the invariant $\omega$ or $\omega_1$.

For each approximation, we use a uniform mesh
\[
 x_j=\frac{j\pi}{M},\qquad j=0,\ldots,M,
\]
and compute the approximate kernels at the interior splitting
points $x=x_j$, $1\leq j<M$. The values of $M$ for the two
approximations are specified in the numerical examples.

To avoid subtracting nearly equal cosines, we evaluate the
right-hand sides using
\begin{equation}\label{eq:En_split}
 E_n(x)=-2\sin\Bigl(nx+\delta_n\Bigl(x-\frac\pi2\Bigr)\Bigr)\sin\frac{\pi\delta_n}{2}
        -\sigma_n\cos\bigl(nx-\delta_n(\pi-x)\bigr),
\end{equation}
where $\rho_n=n+\delta_n$ and $\beta_n=(-1)^n(1+\sigma_n)$.
For the completed pairs, the corrections $\delta_n$ and $\sigma_n$
are evaluated directly from the fitted series.
For the R-D data with $\nu_n\ne0$, we replace $n$ by
$n+\tfrac12$ and use
$(-1)^{n+1}\gamma_n/\nu_n=1+\sigma_n$.
The zero-frequency row is evaluated by taking the limit in the
moment equation.

For the orthogonal projection approximation, we form the Gram
systems using the functions with indices $0\leq n\leq N'$ and
solve them by Cholesky factorization. At each splitting point,
we compute the mean $A_{N'}(x_j)$ of the one-sided diagonal values.
We interpolate these means by a quintic not-a-knot spline $p_N^A$,
extended to the endpoints by its end polynomial pieces.
We recover the potential and the boundary parameters from
\eqref{eq:mean_recovery}, replacing $A$ by $p_N^A$ and $\omega$
by its fitted value $\pi c_1$, and adding $\lambda_0$ to the
recovered potential. The R-D case uses $\mu_0$ and the fitted
value of $\omega_1$; only $h$ is recovered.
We also compute the values of the left-normalized solution at
spectral parameter zero by integrating the projection, as in
\eqref{eq:phi_recovery_numerical}.

For the piecewise Legendre approximation, we choose a nonnegative
integer $m$ and retain at most $m+1$ terms in each expansion.
Let $\rho_N$ be the largest frequency among the given data.
For each splitting point $x$, we choose the truncation indices
according to the empirical rule
\[
 m_L=\min\!\left(m,\left\lfloor\frac{\rho_Nx}{2}\right\rfloor+2\right),
 \qquad
 m_R=\min\!\left(m,\left\lfloor\frac{\rho_N(\pi-x)}{2}\right\rfloor+2\right).
\]
For the R-D problem, $\nu_N$ replaces $\rho_N$.
Asymptotic completion adds equations without increasing the
number of unknown coefficients.

For the R-D problem shifted by $\mu_0$, the first frequency
is zero. Taking the limit in the corresponding moment equation gives
\[
 a_0(x)-\frac{\gamma_0(\pi-x)}{3}\,b_0(x)
 =1+\gamma_0(\pi-x).
\]
To compensate for the $O(\rho_n^{-1})$ decay of the matrix entries,
we multiply row $n$ of \eqref{eq:lsq_bessel}, including its
right-hand side, by $\max(1,\rho_n)$. For the R-D problem,
we use $\max(1,\nu_n)$.
We solve the resulting weighted least-squares system by singular
value decomposition, discarding singular values below $10^{-12}$
times the largest. No singular values were discarded in the
cases reported in the tables. For these cases, the largest
condition numbers of the row-scaled Legendre matrices were
$2.2\cdot10^5$ with completion and $5.1\cdot10^8$ without completion.

We interpolate the one-sided diagonal values of the Legendre
approximation by quintic not-a-knot splines $p_N^\pm$, extended
to $0$ and $\pi$ by their end polynomial pieces.
To recover the potential, we use the value from the longer branch
and the fitted jump:
\begin{equation}\label{eq:qN}
 q_N(x)=\lambda_0+
 \begin{cases}
 -2(p_N^+)'(x),&0<x\leq\pi/2,\\
 -2(p_N^-)'(x),&\pi/2<x<\pi,
 \end{cases}
\end{equation}
\begin{equation}\label{eq:hH_jump}
 h_N=\pi c_1-p_N^+(0),\qquad
 H_N=\pi c_1+p_N^-(\pi).
\end{equation}
These choices avoid the small denominators in
\eqref{eq:traces_from_coeff}. For the R-D data, use $S_N$ and
$\mu_0$, with the fitted value of $\omega_1$ in place of $\pi c_1$;
only $h_N$ is recovered. The values of the left-normalized solution
at spectral parameter zero are obtained from $1-a_0(x_j)$.

For either approximation, we interpolate the computed solution
values by a quintic not-a-knot spline $p_N^\Phi$, including
$p_N^\Phi(0)=1$ and $p_N^\Phi(\pi)=\beta_0$ for the R-R
problem, or $p_N^\Phi(\pi)=0$ for the R-D problem.
Using \eqref{eq:derivative_recovery}, the second recovery formula gives
\[
 q_N^{(\Phi)}=\lambda_0+\frac{(p_N^\Phi)''}{p_N^\Phi},\qquad
 h_N^{(\Phi)}=(p_N^\Phi)'(0),\qquad
 H_N^{(\Phi)}=-\frac{(p_N^\Phi)'(\pi)}{\beta_0}.
\]
Here $\mu_0$ replaces $\lambda_0$ in the R-D case, and no
$H_N^{(\Phi)}$ is recovered. The quotient is evaluated where
$p_N^\Phi\ne0$; in particular, for the R-D problem we evaluate
it away from $\pi$.
Writing $\eta_N=p_N^\Phi-\Phi$, we obtain
\[
 q_N^{(\Phi)}-q =\frac{\eta_N''-(q-\lambda_0)\eta_N}{p_N^\Phi} \quad\hbox{for a.e. }x,
\]
with $\mu_0$ in place of $\lambda_0$ for the R-D problem.
Errors in the computed values can be amplified by
differentiation. We use moderately coarse meshes that still
resolve the variation of the recovered functions. A similar
choice for recovering the potential by spline differentiation
is discussed in \cite[Section~5]{KravchenkoTorba2021}.

For the piecewise Legendre approximation, we check the numerical
recovery by comparing the computed jumps
\[
 J_N(x_j)=K_N(x_j,x_j+)-K_N(x_j,x_j-)
\]
with the fitted constant $\pi c_1$.
We report their variation over the mesh and the difference
between their average and $\pi c_1$. These quantities indicate
how accurately the recovered kernel satisfies the jump relation.
For the Robin--Robin reconstruction defined by \eqref{eq:qN}
and \eqref{eq:hH_jump}, we also have
\[
 h_N+H_N+\frac12\int_0^\pi\bigl(q_N(x)-\lambda_0\bigr)\,dx
 =2\pi c_1-\bigl(p_N^+(\pi/2)-p_N^-(\pi/2)\bigr).
\]
Thus, the same comparison checks the consistency of the potential
and boundary parameters recovered from the diagonal values with
the fitted invariant.

For the piecewise Legendre approximation, the system at each
splitting point has $N'+1$ equations and $p=m_L+m_R+2$ unknown
coefficients. Forming its matrix requires $O(N'p)$ spherical
Bessel function values, and solving the system requires
$O(N'p^2+p^3)$ arithmetic operations. For fixed $m$, the
computational cost therefore grows linearly with the number
of spectral pairs used.
For $m=12$, there are at most $26$ unknown coefficients, and
all the Legendre systems reported in the numerical examples
have more equations than unknowns. A single least-squares
solution provides the coefficients for both recovery formulas.
Constructing the splines requires $O(M)$ additional operations.
Table~\ref{tab:study} reports the Legendre computation times for
$199$ splitting points.

\subsection{Numerical examples}\label{subsec:examples}

Unless stated otherwise, we take $N'=1000$.
For the piecewise Legendre approximation, we use $m=12$
and $M=200$; for the orthogonal projections onto the
Riesz basis functions, we use $M=50$. For the orthogonal projections, interpolation on this coarser mesh
provides additional smoothing before differentiation.
The input consists of $101$ spectral pairs computed by the Neumann
series of Bessel functions representations of the solutions
\cite{KNT17,Kravchenko2020}. We used independent numerical integration to check these data.
In Example~\ref{ex:smooth}, the largest absolute discrepancies were
below $4.0\cdot10^{-12}$ for both eigenvalues and multipliers.
In Example~\ref{ex:corners}, they were below $3.4\cdot10^{-10}$
for eigenvalues and $3.9\cdot10^{-9}$ for multipliers.
The inverse computations use the NSBF data. 

Only the first $N+1$ pairs are supplied to the reconstruction. The asymptotic coefficients are fitted
using the pairs with $\lceil(N+1)/2\rceil\le n\le N$, as described in
Subsection~\ref{subsec:completion}. The remaining pairs are
used to verify the completion's accuracy for $N<n\leq100$.

For the piecewise Legendre approximation, we report
\[
 \varepsilon_K=\max_{1\leq j<M}\max_{\pm}
 |K_N(x_j,x_j\pm)-K_\pm(x_j)|,
\]
and define $\varepsilon_S$ similarly. For an orthogonal projection formed from
$N'+1$ pairs, we use
\[
 \varepsilon_A=\max_{1\leq j<M}|A_{N'}(x_j)-A(x_j)|.
\]
We also report the error of the mean at the fixed point $x=\pi/2$. We write
\[
 e_A(x)=|A_{N'}(x)-A(x)|,
\]
so that $\varepsilon_A$ is the maximum of $e_A(x_j)$ over the
interior points of the projection mesh.

The relative solution error is computed using the formula
\[
 \varepsilon_\Phi=
 \frac{\max_{t\in\mathcal G}|p_N^\Phi(t)-\Phi(t)|}
      {\max_{t\in\mathcal G}|\Phi(t)|},
 \qquad \mathcal G=\{j\pi/628:0\leq j\leq628\},
\]
where the reference values of $\Phi$ are obtained by independent
numerical integration. For the recovered potential, we report
\[
 \varepsilon_{q,2}=\frac{\|q_N-q\|_{L^2(D)}}{\|q\|_{L^2(D)}},
 \qquad
 \varepsilon_{q,\infty}=
 \frac{\|q_N-q\|_{L^\infty(I)}}{\|q\|_{L^\infty(0,\pi)}},
 \qquad I=[0.1,\pi-0.1],
\]
with $D=(0,\pi)$ for R-R data and $D=I$ for R-D data.
The reported norms are evaluated on $\mathcal G$, using the
trapezoidal rule for the $L^2$ norms. The same error notation is
used for both recovery formulas, which are identified in the tables.

The reported computation times include fitting the asymptotic
coefficients, forming and solving the linear systems at all
$199$ splitting points, constructing the splines, and
evaluating both recovery formulas. They exclude spectral data
generation and error evaluation. The computations used Python~3.12,
NumPy~2.3.5 and SciPy~1.17.0 on an Intel Xeon Platinum 8573C processor. The linear algebra
routines used a single thread.

\begin{ex}\label{ex:smooth}
Consider
\[
 q(x)=1+\cos3x+\frac{x}{2}\sin x,\qquad h=-1.8,\qquad H=-1.4.
\]
Tables~\ref{tab:example_e} and~\ref{tab:example_f} compare recovery
from the diagonal values and from $\Phi$. Figure~\ref{fig:example}
shows the diagonal reconstruction. With $N=40$ and $N'=1000$, the relative $L^2$-errors of the recovered
Robin--Robin potential are $1.0\cdot10^{-8}$ and $6.9\cdot10^{-8}$, respectively, although $\varepsilon_\Phi$ is only $2.6\cdot10^{-11}$.
Refining the reconstruction mesh from $M=200$ to $800$ increases the
latter potential error from $6.9\cdot10^{-8}$ to $2.8\cdot10^{-6}$,
while the solution error remains below $2.6\cdot10^{-11}$. 
We omit the case $N'=N=20$, since, with the chosen
polynomial degrees, some systems have up to $26$ unknown
coefficients but only $21$ moment equations.
For $N=20$, we therefore report only the results
obtained with asymptotic completion.

Table~\ref{tab:study} shows the effect of increasing the completion
length. For $N'\ge500$, the relative $L^2$ potential error remains
near $10^{-8}$, while the computation time grows approximately
linearly. The computed jumps agree increasingly well with the fitted
invariant, without a substantial further reduction in the relative potential error
$\varepsilon_{q,2}$.

\begin{table}[htbp]
\centering
\setlength{\tabcolsep}{3.5pt}
\begin{tabular}{@{}rrlccccc@{}}
\hline
$N$ & $N'$ & formula & $\varepsilon$ & $\varepsilon_{q,2}$ & $\varepsilon_{q,\infty}$ & $|h_N-h|$ & $|H_N-H|$ \\
\hline
20 & 1000 & diagonal & $1.7\cdot10^{-7}$ & $7.3\cdot10^{-7}$ & $1.5\cdot10^{-7}$ & $2.2\cdot10^{-7}$ & $2.7\cdot10^{-7}$ \\
 &  & $\Phi$ & $2.7\cdot10^{-9}$ & $6.7\cdot10^{-7}$ & $1.4\cdot10^{-7}$ & $2.3\cdot10^{-7}$ & $2.3\cdot10^{-7}$ \\
40 & $N$ & diagonal & $1.5\cdot10^{-2}$ & $1.7\cdot10^{-4}$ & $6.6\cdot10^{-5}$ & $2.3\cdot10^{-5}$ & $3.3\cdot10^{-6}$ \\
 &  & $\Phi$ & $6.9\cdot10^{-8}$ & $5.7\cdot10^{-5}$ & $1.4\cdot10^{-4}$ & $5.8\cdot10^{-6}$ & $5.7\cdot10^{-6}$ \\
40 & 1000 & diagonal & $1.7\cdot10^{-9}$ & $1.0\cdot10^{-8}$ & $1.5\cdot10^{-9}$ & $1.8\cdot10^{-9}$ & $3.1\cdot10^{-9}$ \\
 &  & $\Phi$ & $2.6\cdot10^{-11}$ & $6.9\cdot10^{-8}$ & $4.7\cdot10^{-8}$ & $1.0\cdot10^{-8}$ & $6.5\cdot10^{-9}$ \\
80 & $N$ & diagonal & $2.2\cdot10^{-2}$ & $8.2\cdot10^{-6}$ & $7.8\cdot10^{-6}$ & $8.9\cdot10^{-7}$ & $6.4\cdot10^{-7}$ \\
 &  & $\Phi$ & $6.5\cdot10^{-9}$ & $5.1\cdot10^{-6}$ & $1.4\cdot10^{-5}$ & $3.3\cdot10^{-7}$ & $5.5\cdot10^{-8}$ \\
80 & 1000 & diagonal & $4.5\cdot10^{-10}$ & $8.7\cdot10^{-10}$ & $1.1\cdot10^{-9}$ & $2.2\cdot10^{-10}$ & $3.3\cdot10^{-10}$ \\
 &  & $\Phi$ & $1.7\cdot10^{-11}$ & $4.7\cdot10^{-8}$ & $4.5\cdot10^{-8}$ & $7.8\cdot10^{-9}$ & $2.1\cdot10^{-9}$ \\
\hline
\end{tabular}
\caption{Example~\ref{ex:smooth}, Problem~\ref{prob:endpoint_data}. Piecewise Legendre approximation with $m=12$ and $M=200$. The column $\varepsilon$ gives $\varepsilon_K$ for the diagonal formula and $\varepsilon_\Phi$ for the $\Phi$ formula. The remaining errors correspond to the recovery formula named in each row.}
\label{tab:example_e}
\end{table}

\begin{table}[htbp]
\centering
\setlength{\tabcolsep}{3.5pt}
\begin{tabular}{@{}rrlcccc@{}}
\hline
$N$ & $N'$ & formula & $\varepsilon$ & $\varepsilon_{q,2}$ & $\varepsilon_{q,\infty}$ & $|h_N-h|$ \\
\hline
20 & 1000 & diagonal & $3.2\cdot10^{-7}$ & $4.6\cdot10^{-8}$ & $2.3\cdot10^{-7}$ & $5.1\cdot10^{-7}$ \\
 &  & $\Phi$ & $5.4\cdot10^{-9}$ & $3.9\cdot10^{-7}$ & $2.7\cdot10^{-6}$ & $5.1\cdot10^{-7}$ \\
40 & $N$ & diagonal & $1.9\cdot10^{-1}$ & $1.5\cdot10^{-5}$ & $4.6\cdot10^{-5}$ & $7.1\cdot10^{-6}$ \\
 &  & $\Phi$ & $2.6\cdot10^{-8}$ & $4.4\cdot10^{-5}$ & $1.3\cdot10^{-4}$ & $3.1\cdot10^{-6}$ \\
40 & 1000 & diagonal & $4.7\cdot10^{-9}$ & $7.0\cdot10^{-10}$ & $2.7\cdot10^{-9}$ & $8.4\cdot10^{-9}$ \\
 &  & $\Phi$ & $5.9\cdot10^{-11}$ & $3.0\cdot10^{-7}$ & $1.7\cdot10^{-6}$ & $1.6\cdot10^{-8}$ \\
80 & $N$ & diagonal & $6.6\cdot10^{-2}$ & $1.2\cdot10^{-6}$ & $4.9\cdot10^{-6}$ & $3.7\cdot10^{-7}$ \\
 &  & $\Phi$ & $1.6\cdot10^{-9}$ & $2.3\cdot10^{-6}$ & $1.0\cdot10^{-5}$ & $9.9\cdot10^{-8}$ \\
80 & 1000 & diagonal & $1.8\cdot10^{-10}$ & $2.7\cdot10^{-10}$ & $1.1\cdot10^{-9}$ & $5.8\cdot10^{-11}$ \\
 &  & $\Phi$ & $1.7\cdot10^{-11}$ & $1.7\cdot10^{-7}$ & $9.9\cdot10^{-7}$ & $7.8\cdot10^{-9}$ \\
\hline
\end{tabular}
\caption{Example~\ref{ex:smooth}, Problem~\ref{prob:derivative_data}. Piecewise Legendre approximation with $m=12$ and $M=200$. The relative potential errors are evaluated on $I$. The column $\varepsilon$ gives $\varepsilon_S$ for the diagonal formula and $\varepsilon_\Phi$ for the $\Phi$ formula.}
\label{tab:example_f}
\end{table}

\begin{table}[htbp]
\centering
\setlength{\tabcolsep}{4pt}
\begin{tabular}{@{}rrccccc@{}}
\hline
$N'$ & time [s] & $\varepsilon_K$ & jump variation & jump difference
& $\varepsilon_{q,2}$ & $\varepsilon_{q,\infty}$ \\
\hline
$N$ & 0.10 & $1.5\cdot10^{-2}$ & $1.4\cdot10^{-3}$ & $1.5\cdot10^{-4}$ & $1.7\cdot10^{-4}$ & $6.6\cdot10^{-5}$ \\
200 & 0.15 & $3.3\cdot10^{-7}$ & $2.8\cdot10^{-8}$ & $1.2\cdot10^{-9}$ & $1.1\cdot10^{-7}$ & $1.9\cdot10^{-8}$ \\
500 & 0.25 & $2.3\cdot10^{-9}$ & $2.8\cdot10^{-10}$ & $7.4\cdot10^{-11}$ & $1.2\cdot10^{-8}$ & $3.7\cdot10^{-9}$ \\
1000 & 0.44 & $1.7\cdot10^{-9}$ & $1.1\cdot10^{-10}$ & $3.0\cdot10^{-11}$ & $1.0\cdot10^{-8}$ & $1.5\cdot10^{-9}$ \\
2000 & 0.81 & $1.5\cdot10^{-9}$ & $4.9\cdot10^{-11}$ & $1.4\cdot10^{-11}$ & $9.9\cdot10^{-9}$ & $8.7\cdot10^{-10}$ \\
5000 & 1.92 & $1.4\cdot10^{-9}$ & $1.8\cdot10^{-11}$ & $5.1\cdot10^{-12}$ & $9.8\cdot10^{-9}$ & $6.3\cdot10^{-10}$ \\
10000 & 3.83 & $1.4\cdot10^{-9}$ & $9.0\cdot10^{-12}$ & $2.5\cdot10^{-12}$ & $1.0\cdot10^{-8}$ & $7.3\cdot10^{-10}$ \\
\hline
\end{tabular}
\caption{Example~\ref{ex:smooth}, Robin--Robin data with $N=40$:
dependence on the completion length. Recovery is by the diagonal formula.
The jump variation is
$( (M-1)^{-1}\sum_j|J_N(x_j)-\overline J_N|^2)^{1/2}$,
where $\overline J_N$ is the average computed jump; the jump difference
is $|\overline J_N-\pi c_1|$. Times cover both recovery formulas
at $199$ splitting points, as specified in the text.}
\label{tab:study}
\end{table}

\begin{figure}[htbp]
\centering
\includegraphics[width=\textwidth]{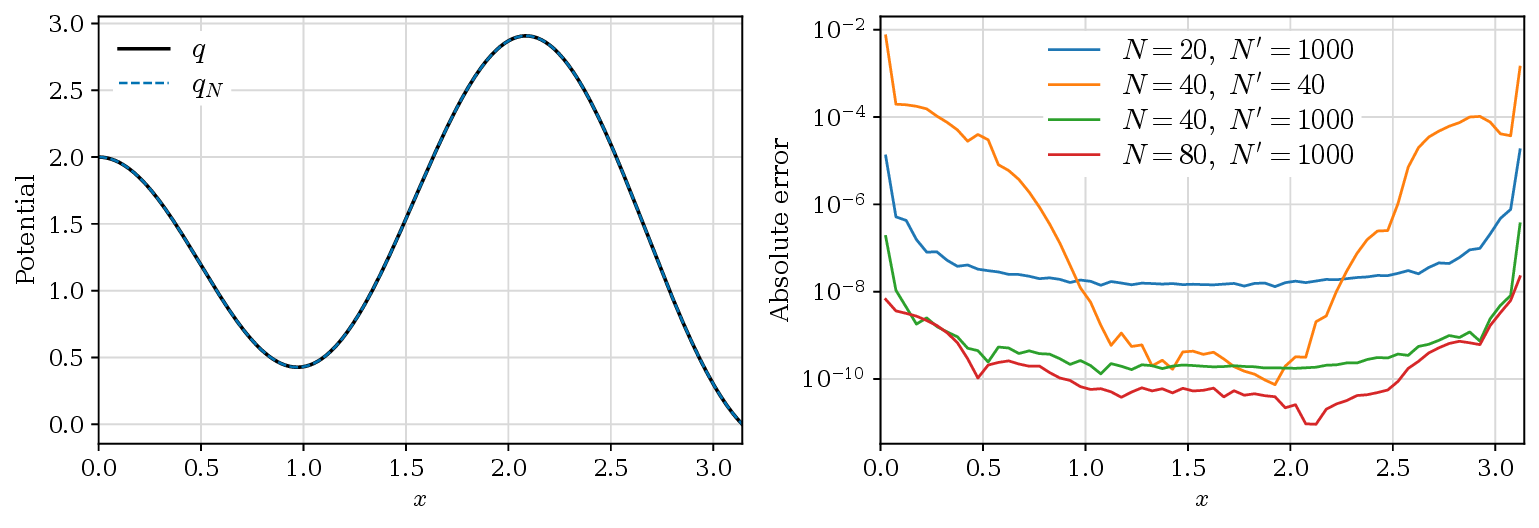}
\caption{Example~\ref{ex:smooth}, Robin--Robin data. Left: the potential
and its diagonal reconstruction from $21$ pairs completed up to
$N'=1000$. Right: upper envelopes of the absolute pointwise errors,
formed by taking maxima over intervals of length $0.05$, for
$N=20,40,80$ with completion to $N'=1000$, and for $N=N'=40$.}
\label{fig:example}
\end{figure}

For comparison, Table~\ref{tab:schemes} reports errors in the
diagonal means and in the solution at spectral parameter zero for
the same $41$ given Robin--Robin pairs. Each orthogonal projection
uses the pairs with $0\le n\le N'$: $N=40$ is the index of the
last given spectral pair, while $N'$ is the projection order.
Pairs with $N<n\le N'$ are supplied by asymptotic completion.
At the midpoint, the products $N'e_A(\pi/2)$ remain close to $0.39$,
consistent with the estimate \eqref{eq:projection_mean_rate_H1}.
At $x=1.3$, the errors oscillate with $N'$, as shown in
Figure~\ref{fig:schemes}.

The potential recovered from the projected means is considerably
more accurate away from the endpoints. For $N=40$, $N'=1000$
and $M=50$, the relative maximum error decreases from
$8.2\cdot10^{-1}$ on $[0.1,\pi-0.1]$ to $5.3\cdot10^{-3}$
on $[0.5,\pi-0.5]$. Both errors are normalized by
$\|q\|_{L^\infty(0,\pi)}$.

\begin{table}[htbp]
\centering
\begin{tabular}{rccc}
\hline
$N'$ & $e_A(\pi/2)$ & $\varepsilon_A$ & $\varepsilon_\Phi$ \\
\hline
40 & $9.7\cdot10^{-3}$ & $1.3$ & $1.9\cdot10^{-1}$ \\
200 & $2.0\cdot10^{-3}$ & $6.4\cdot10^{-1}$ & $5.4\cdot10^{-2}$ \\
1000 & $4.0\cdot10^{-4}$ & $1.4\cdot10^{-1}$ & $1.1\cdot10^{-2}$ \\
\hline
\end{tabular}
\caption{Example~\ref{ex:smooth}, Robin--Robin data with $N=40$.
Errors in the orthogonal-projection means and in the interpolated
solution values, using $M=50$.}
\label{tab:schemes}
\end{table}

\begin{figure}[htbp]
\centering
\includegraphics[width=\textwidth]{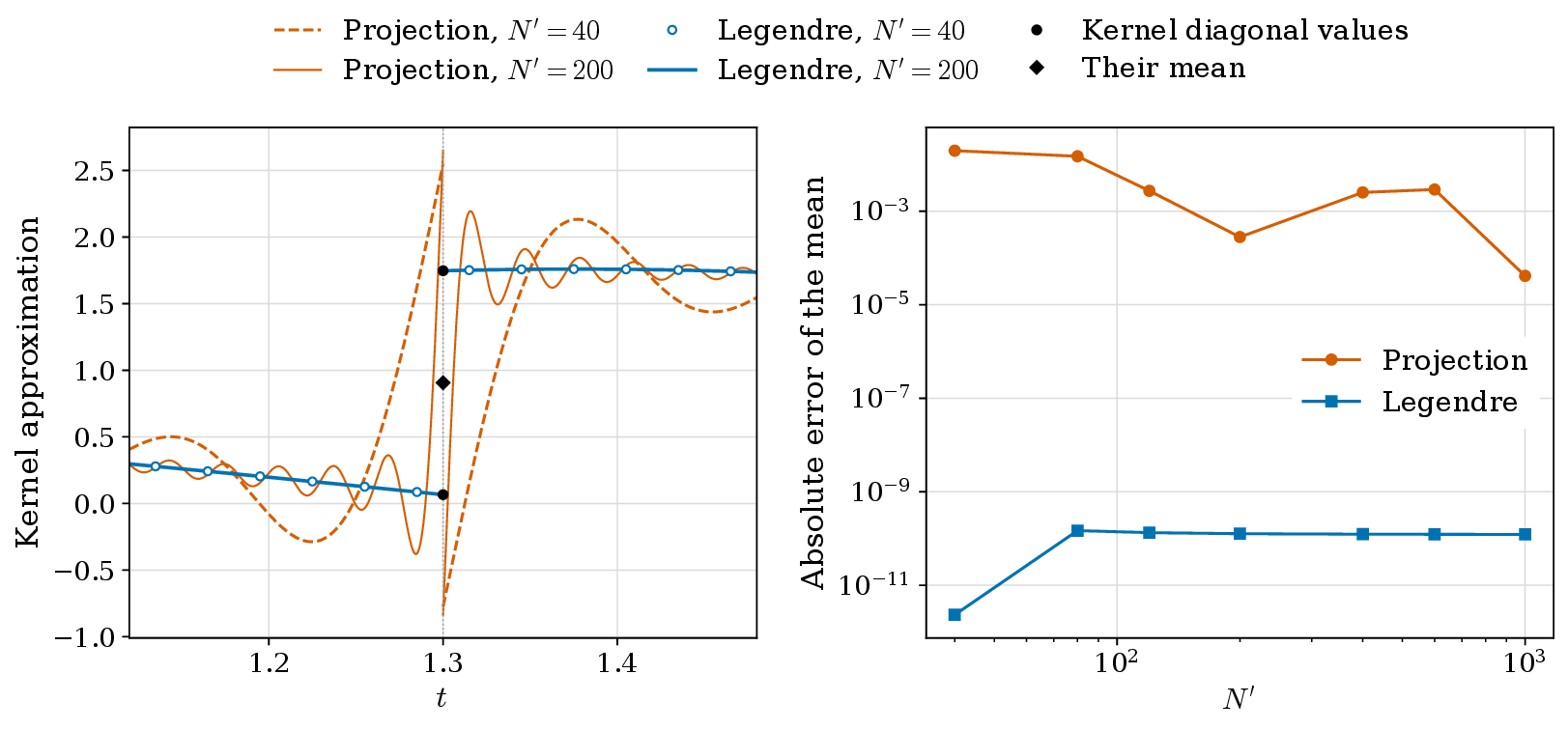}
\caption{Example~\ref{ex:smooth}, $N=40$. Left: orthogonal projections
and piecewise Legendre approximations with $N'=40$ and $200$ near
$t=x=1.3$. The Legendre approximation with $N'=40$ is shown by
circles; it overlaps the $N'=200$ curve at this scale. The black
markers indicate the known one-sided diagonal values and their mean.
Right: errors of the means at $x=1.3$ as $N'$ increases, using the
same given and completed spectral pairs for both methods at each $N'$.}\label{fig:schemes}
\end{figure}

Figure~\ref{fig:projection_recovery} compares the errors of the
projected means, the solution at spectral parameter zero, and the
potentials recovered from them. The potential errors are larger near
the endpoints and substantially smaller on $[0.5,\pi-0.5]$.

\begin{figure}[htbp]
\centering
\includegraphics[width=\textwidth]{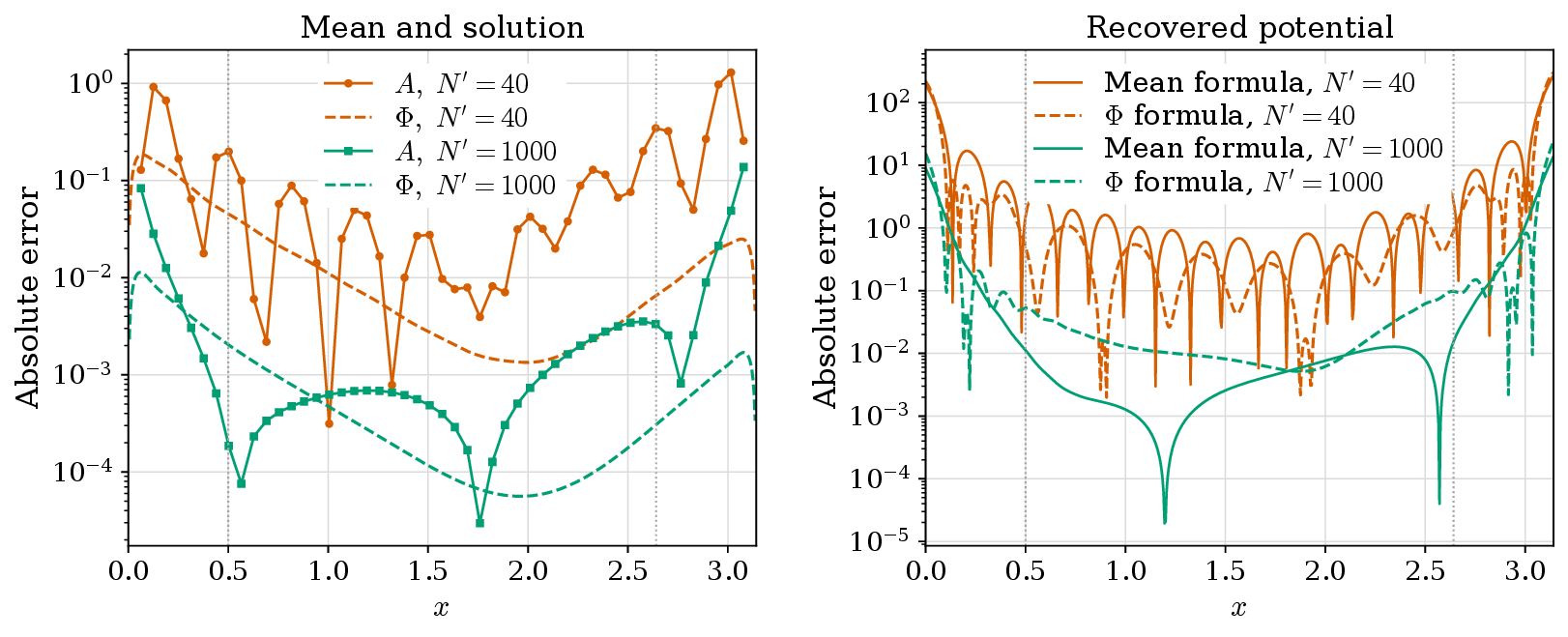}
\caption{Example~\ref{ex:smooth}, Robin--Robin data with $N=40$,
$N'=40$ and $1000$, and $M=50$. Left: absolute errors of the
projection means at the interior mesh points and of the interpolated
solution $\Phi$ on the evaluation grid. Right: absolute potential
errors obtained by differentiating the interpolated means and by the
$\Phi$ formula. The dotted vertical lines mark $0.5$ and $\pi-0.5$.}
\label{fig:projection_recovery}
\end{figure}

\end{ex}

\begin{figure}[htbp]
\centering
\includegraphics[width=\textwidth]{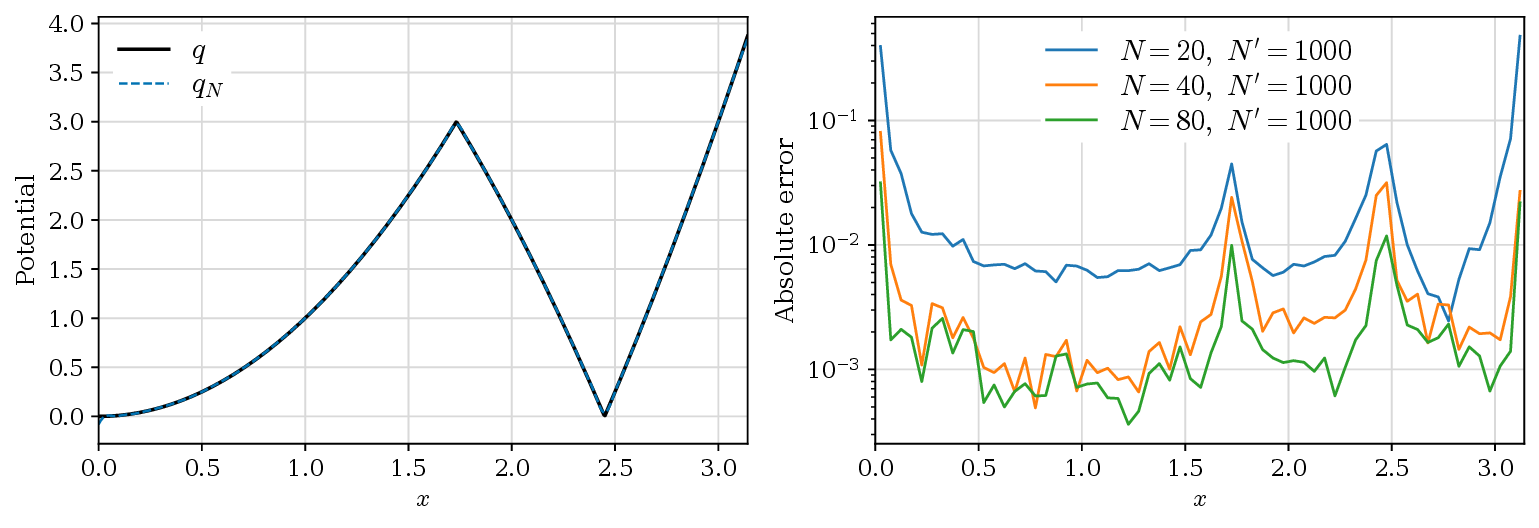}
\caption{Example~\ref{ex:corners}, Robin--Robin data. Left: the potential
and its diagonal reconstruction from $41$ pairs completed up to
$N'=1000$. Right: upper envelopes of the absolute pointwise errors
for $N=20,40,80$, all with $N'=1000$.}
\label{fig:example_abs}
\end{figure}

\begin{ex}\label{ex:corners}
Consider
\[
 q(x)=\bigl|3-|x^2-3|\bigr|,\qquad h=-1,\qquad H=-2.
\]
The potential is Lipschitz, with corners at $\sqrt3$ and $\sqrt6$.
For $N=40$ and $80$, the fitting rule retains one correction term
in each asymptotic series. On $N<n\leq100$, the maximum frequency
discrepancies for the Robin--Robin data are $1.1\cdot10^{-5}$ and $1.3\cdot10^{-6}$, respectively.
The relative $L^2$ error of the potential recovered by the diagonal formula decreases from
$3.3\cdot10^{-3}$ to $1.2\cdot10^{-3}$ as $N$ increases
from $40$ to $80$. Without completion, both recovery formulas give large errors
for these choices of the polynomial degrees. For the 
case $N=N'=40$, the largest condition number is
$1.6\cdot10^8$, compared with $6.0\cdot10^4$ after completion
to $N'=1000$. This poor conditioning helps explain the large
kernel error without completion. Table~\ref{tab:example_abs} and Figure~\ref{fig:example_abs} show that
completion gives useful reconstructions, but their accuracy is lower
than in the smooth example.
\end{ex}

\begin{table}[htbp]
\centering
\setlength{\tabcolsep}{3pt}
\begin{tabular}{@{}crrcccccc@{}}
\hline
 & & & & & \multicolumn{2}{c}{$\varepsilon_{q,2}$}
 & \multicolumn{2}{c}{$|h_N-h|$} \\
\cline{6-7}\cline{8-9}
data & $N$ & $N'$ & $\varepsilon_{\mathrm{ker}}$ & $\varepsilon_\Phi$
& diagonal & $\Phi$ & diagonal & $\Phi$ \\
\hline
RR & 20 & 1000 & $6.9\cdot10^{-3}$ & $1.4\cdot10^{-4}$ & $2.7\cdot10^{-2}$ & $2.7\cdot10^{-2}$ & $9.2\cdot10^{-3}$ & $9.2\cdot10^{-3}$ \\
 & 40 & $N$ & $3.0\cdot10^{5}$ & $1.7\cdot10^{-1}$ & $1.2\cdot10^{2}$ & $6.1\cdot10^{2}$ & $4.7\cdot10^{-1}$ & $1.6\cdot10^{-1}$ \\
 & 40 & 1000 & $5.0\cdot10^{-4}$ & $5.0\cdot10^{-6}$ & $3.3\cdot10^{-3}$ & $3.9\cdot10^{-3}$ & $8.9\cdot10^{-4}$ & $8.6\cdot10^{-4}$ \\
 & 80 & $N$ & $2.3\cdot10^{4}$ & $4.6\cdot10^{-3}$ & $1.4$ & $1.6$ & $4.7\cdot10^{-2}$ & $1.6\cdot10^{-2}$ \\
 & 80 & 1000 & $1.3\cdot10^{-4}$ & $1.2\cdot10^{-6}$ & $1.2\cdot10^{-3}$ & $2.6\cdot10^{-3}$ & $2.2\cdot10^{-4}$ & $2.0\cdot10^{-4}$ \\
\hline
RD & 20 & 1000 & $2.8\cdot10^{-3}$ & $5.9\cdot10^{-5}$ & $5.5\cdot10^{-3}$ & $6.5\cdot10^{-3}$ & $4.0\cdot10^{-3}$ & $4.0\cdot10^{-3}$ \\
 & 40 & $N$ & $5.2\cdot10^{5}$ & $2.6\cdot10^{-1}$ & $1.3\cdot10^{2}$ & $4.9\cdot10^{2}$ & $1.3\cdot10^{-1}$ & $2.3\cdot10^{-1}$ \\
 & 40 & 1000 & $2.3\cdot10^{-4}$ & $1.7\cdot10^{-5}$ & $2.0\cdot10^{-3}$ & $4.6\cdot10^{-3}$ & $3.0\cdot10^{-4}$ & $3.0\cdot10^{-4}$ \\
 & 80 & $N$ & $1.0\cdot10^{5}$ & $4.1\cdot10^{-3}$ & $1.9$ & $2.9$ & $1.5\cdot10^{-2}$ & $1.6\cdot10^{-2}$ \\
 & 80 & 1000 & $1.3\cdot10^{-4}$ & $1.8\cdot10^{-5}$ & $8.6\cdot10^{-4}$ & $4.2\cdot10^{-3}$ & $2.0\cdot10^{-4}$ & $9.5\cdot10^{-5}$ \\
\hline
\end{tabular}
\caption{Example~\ref{ex:corners}, piecewise Legendre approximation,
$m=12$, $M=200$. Here $\varepsilon_{\mathrm{ker}}$ means $\varepsilon_K$
for R-R data (RR) and $\varepsilon_S$ for R-D data (RD).
Potential errors for R-D are evaluated on $I$.}
\label{tab:example_abs}
\end{table}

\subsection{Sensitivity to perturbed data}\label{subsec:noise_sensitivity}

We also examine the effect of perturbing the Robin--Robin data
in Example~\ref{ex:smooth}. We take $N=40$, $m=12$ and $M=200$,
and compare $N'=N$ with $N'=1000$. After the spectral shift, we
keep $\rho_0=0$ and the subtracted eigenvalue fixed. Independent
uniform errors in $[-\delta,\delta]$ are added to the other given
frequencies, and each given multiplier is multiplied by an
independent factor $1+\delta\zeta_n$, with $\zeta_n$ uniform on
$[-1,1]$. The asymptotic coefficients and the completed pairs are
computed again for every realization.

Table~\ref{tab:noise_sensitivity} reports the median relative
$L^2$ error of the potential recovered by the diagonal formula.
For each nonzero perturbation level, we use five realizations
with fixed random seeds. The unperturbed case is computed once.

\begin{table}[htbp]
\centering
\begin{tabular}{ccc}
\hline
$\delta$ & $N'=N=40$ & $N'=1000$ \\
\hline
$0$ & $1.7\cdot10^{-4}$ & $1.0\cdot10^{-8}$ \\
$10^{-8}$ & $1.1\cdot10^{-2}$ & $2.9\cdot10^{-6}$ \\
$10^{-6}$ & $1.1$ & $1.9\cdot10^{-4}$ \\
$10^{-4}$ & $1.3\cdot10^{2}$ & $1.7\cdot10^{-2}$ \\
\hline
\end{tabular}
\caption{Example~\ref{ex:smooth}, Robin--Robin data:
relative $L^2$ potential errors under perturbations of the given
frequencies and multipliers. Recovery uses the piecewise Legendre
approximation and the diagonal formula.}
\label{tab:noise_sensitivity}
\end{table}

\section{Conclusions}
\label{sec:conclusions}

For the two inverse Sturm--Liouville problems considered here,
we have proved the Riesz basis property of the piecewise
trigonometric systems constructed from the spectral data.
At every interior splitting point, the corresponding moment
problem determines the branches of a combined transmutation
kernel and gives direct recovery of the potential and boundary
parameters.

For finite orthogonal projections, we obtained a sharp asymptotic
formula for the $L^2$ error and convergence of the diagonal means.
Their error is $o(N^{-1/2})$ for $L^2$ potentials and $O(N^{-1})$
for $H^1$ potentials. An analytic Robin--Robin example shows that
the latter rate is sharp and that the derivatives of the finite
means need not converge. Numerical recovery from these means
consequently depends on the smoothing and differentiation procedure.

On the other hand, an alternative approach - the piecewise Legendre approximation leads to linear
systems with few unknown coefficients. The numerical examples
compare both approximations and recovery formulas, and illustrate
the effect of spectral completion and differentiation. The perturbation
test also shows lower sensitivity after completion in the smooth example.
Convergence and stability of the Legendre approximation procedure, the effect
of asymptotic completion, and the choice of the polynomial degrees 
and the interpolation mesh require further investigation.

\section*{Funding information}
The research of V.~V.~Kravchenko was partially supported by Ministry of Education and Science of Russia, under Grant Agreement No. 075-02-2026-1316. J. D. Cardona-Gutierrez was supported by a scholarship from SECIHTI, Mexico, which made possible the completion of the PhD program at the Department of Mathematics, Cinvestav, during which part of this research was conducted.

\section*{Data availability}
The spectral data and the codes used in Section~\ref{sec:numerics} are
available from the authors upon reasonable request.

\section*{Conflict of interest}
The authors declare that they have no conflict of interest.

\appendix
\section{Proofs of Propositions~\ref{prop:projection_error}
and~\ref{prop:diagonal_mean}}
\label{app:projection_error}

We consider the R-R and R-D problems together. Recall that,
for every fixed $x\in(0,\pi)$, the assumption $q\in L^2(0,\pi)$ gives
\[
 K_L(x,\cdot)\in H^1(0,x),\qquad
 K_R(x,\cdot),\,S_R(x,\cdot)\in H^1(x,\pi).
\]
Thus the combined kernels have one-sided values at $t=x$.
If, in addition, $q\in H^1(0,\pi)$, each branch belongs to $H^2$
on its subinterval, see \cite{Levitan1987,Marchenko1986}.
We use this additional regularity in the proof of
Proposition~\ref{prop:diagonal_mean}.
Derivatives and integrations by parts below are taken separately
on $(0,x)$ and $(x,\pi)$.

\begin{proof}[Proof of Proposition~\ref{prop:projection_error}]
Fix $x\in(0,\pi)$. We use the notation
\[
\begin{array}{llll}
 Z=K(x,\cdot),&v_n=e_n(\cdot;x),&
 \Omega=\omega,&\alpha=0
\end{array}
\]
for the R-R problem, and
\[
\begin{array}{llll}
 Z=S(x,\cdot),&v_n=f_n(\cdot;x),&
 \Omega=\omega_1,&\alpha=\tfrac12
\end{array}
\]
for the R-D problem. Write $[z]_x=z(x+)-z(x-)$ for the jump
of a function at $x$. The moment equations and the definitions of
the basis functions give
\[
 [Z]_x=\Omega,\qquad [v_n]_x=-\langle v_n,Z\rangle.
\]
Let $p_N$ be the orthogonal projection of $Z$ onto
$\mathcal V_N=\operatorname{span}\{v_0,\ldots,v_N\}$, and define
\[
 k_n=n+\alpha,\qquad g_n(t)=\cos(k_nt),\qquad r_n=v_n-g_n.
\]
Since $\{v_n\}$ is a Riesz basis, there is a unique
$\{\theta_n\}\in\ell^2$ such that
$Z=\sum_{n\ge0}\theta_nv_n$ in $L^2(0,\pi)$.

We first collect the estimates needed in both proofs. For $n\ge N_1$,
define
\[
 \begin{array}{lll}
 a_n=k_n(\rho_n-k_n),&b_n=k_n\bigl((-1)^n\beta_n-1\bigr),
   &\alpha=0,\\[1mm]
 a_n=k_n(\nu_n-k_n),&
 b_n=k_n\bigl((-1)^{n+1}\gamma_n/\nu_n-1\bigr),
   &\alpha=\tfrac12.
 \end{array}
\]
By \eqref{eq:asym1}, \eqref{eq:asym_phi}, and
\eqref{eq:asym_gamma_normalized}, both sequences are bounded.
Taylor's formula then gives
\begin{equation}\label{eq:app_function_difference}
 r_n(t)=
 \begin{cases}
 -\dfrac{a_nt}{k_n}\sin(k_nt)+Q_n^L(t),&0\leq t<x,\\[2mm]
 \dfrac{a_n(\pi-t)}{k_n}\sin(k_nt)
       +\dfrac{b_n}{k_n}\cos(k_nt)+Q_n^R(t),&x<t\leq\pi,
 \end{cases}
\end{equation}
where, on the respective branches,
\[
 \|Q_n^L\|_\infty+\|Q_n^R\|_\infty\leq Ck_n^{-2},
 \qquad
 \|(Q_n^L)'\|_\infty+\|(Q_n^R)'\|_\infty\leq Ck_n^{-1}.
\]
The derivative estimates follow by applying Taylor's formula to the
derivatives as well. All bounds are uniform up to the endpoints of
each branch, with the corresponding one-sided value at $x$.
In particular, $\|r_n\|_\infty\leq C/k_n$ on each branch.

Differentiating the leading terms in
\eqref{eq:app_function_difference} and using orthogonality of the
sine and cosine systems gives, for every finitely supported sequence
$\{z_n\}$,
\begin{equation}\label{eq:app_derivative_operator}
 \left\|\sum_{n\ge0}z_nr_n'\right\|_2
 \leq C\|\{z_n\}\|_{\ell^2}.
\end{equation}
Here the remainder terms are bounded by the Cauchy--Schwarz
inequality and $\sum_{n\ge N_1}k_n^{-2}<\infty$.
The finitely many indices below $N_1$ give smooth functions on
each branch and satisfy the same bound after increasing $C$.
Similarly, for $N\geq N_1$,
\begin{equation}\label{eq:app_series_tails}
 \begin{aligned}
 \left\|\sum_{n>N}z_nr_n\right\|_2
 &\leq\frac{C}{N}\|\{z_n\}_{n>N}\|_{\ell^2},\\
 \sum_{n>N}|z_nr_n(x\pm)|
 &\leq\frac{C}{\sqrt N}\|\{z_n\}_{n>N}\|_{\ell^2}.
 \end{aligned}
\end{equation}
For the first inequality, orthogonality estimates the leading
series, while the $Q_n^L,Q_n^R$ series has norm at most
$C(\sum_{n>N}k_n^{-4})^{1/2}\|\{z_n\}_{n>N}\|_{\ell^2}$.
The second inequality follows from $|r_n(x\pm)|\leq C/k_n$
and the Cauchy--Schwarz inequality.
Applying these bounds to differences of partial sums shows that
\[
 R=\sum_{n\ge0}\theta_nr_n
\]
converges in $H^1$ on each subinterval and uniformly on $[0,x)$
and $(x,\pi]$. We may therefore take one-sided limits term by term,
and obtain, similarly to \eqref{eq:finite_projection_jump},
\[
 [R]_x=-\sum_{n\ge0}\theta_n\langle v_n,Z\rangle
       =-\|Z\|_2^2.
\]
The last equality follows by taking the scalar product of
$Z=\sum_{n\ge0}\theta_nv_n$ with $Z$. Consequently,
$Y=Z-R$ has $H^1$ branches and
\begin{equation}\label{eq:app_jump_Y}
 [Y]_x=\Omega+\|Z\|_2^2=:J.
\end{equation}
Moreover, $Y=\sum_{n\ge0}\theta_ng_n$ in $L^2(0,\pi)$.
For $k_n>0$, integration by parts, using \eqref{eq:app_jump_Y}, gives
\begin{equation}\label{eq:app_theta_asymptotic}
 \theta_n=-\frac{2J\sin(k_nx)}{\pi k_n}
              +\frac{\eta_n}{k_n},\quad 
 \eta_n=-\frac2\pi\left(
  \int_0^xY'(t)\sin(k_nt)\,dt
  +\int_x^\pi Y'(t)\sin(k_nt)\,dt\right).
\end{equation}
There is no endpoint contribution: at $0$ the sine vanishes;
at $\pi$, either $\sin(k_n\pi)=0$ or, in the R-D case,
$Y(\pi)=0$, since $Z(\pi)=r_n(\pi)=0$.
The normalization factor is $2/\pi$ because
$\|g_n\|_2^2=\pi/2$ when $k_n>0$.
Bessel's inequality gives $\{\eta_n\}\in\ell^2$.

We shall use the following trigonometric estimate in all
three arguments. Summing the identities for
$2\sin x\cos(2k_nx)$ and $2\sin x\sin(2k_nx)$ gives
\begin{equation}\label{eq:trigonometric_sums}
 \begin{aligned}
 \sum_{n=l}^m\cos(2k_nx)
 &=\frac{\sin((2k_m+1)x)-\sin((2k_l-1)x)}{2\sin x},\\
 \sum_{n=l}^m\sin(2k_nx)
 &=\frac{\cos((2k_l-1)x)-\cos((2k_m+1)x)}{2\sin x}.
 \end{aligned}
\end{equation}
Thus, for fixed $x\in(0,\pi)$,
\begin{equation}\label{eq:bound_cosine_sums}
 \left|\sum_{n=l}^m\cos(2k_nx)\right|\leq\frac1{|\sin x|},
 \qquad
 \left|\sum_{n=l}^m\sin(2k_nx)\right|\leq\frac1{|\sin x|}.
\end{equation}
For every fixed $s>0$, we apply Abel's identity using
\eqref{eq:bound_cosine_sums} and then bound the
resulting sum by comparison with an integral to obtain
\begin{equation}\label{eq:app_abel_tails}
 \left|\sum_{n>N}\frac{\cos(2k_nx)}{k_n^s}\right|
 +\left|\sum_{n>N}\frac{\sin(2k_nx)}{k_n^s}\right|
 \leq C_x k_{N+1}^{-s}.
\end{equation}
In particular,
\begin{equation}\label{eq:sum_sin_squate}
 \sum_{n>N}\frac{\sin^2(k_nx)}{k_n^2}=\frac1{2N}+O_x(N^{-2}).   
\end{equation}
The squared norm of the $\eta_n/k_n$ terms in
\eqref{eq:app_theta_asymptotic} is $O(N^{-2})$.
Their mixed term with the sine terms is $O_x(N^{-3/2})$
by the Cauchy--Schwarz inequality. Hence
\begin{equation}\label{eq:app_coefficient_tail}
 \sum_{n>N}|\theta_n|^2
 =\frac{2J^2}{\pi^2N}+o(N^{-1}).
\end{equation}

We next compare $p_N$ with
$s_N=\sum_{n=0}^N\theta_nv_n$. Define
\[
 \mathcal R_N=\sum_{n>N}\theta_nr_n,\qquad
 h_N(t)=\sum_{n>N}\frac{\theta_n}{k_n}\sin(k_nt).
\]
The series for $h_N$ converges in $H^1(0,\pi)$ and uniformly,
and $Z-s_N=h_N'+\mathcal R_N$. Orthogonality,
\eqref{eq:app_series_tails}, and \eqref{eq:app_coefficient_tail} give
\[
 \|\mathcal R_N\|_2+\|h_N\|_2=O(N^{-3/2}),
 \qquad |h_N(x)|=O(N^{-1}).
\]
For $u=\sum_{m=0}^N\zeta_mv_m\in\mathcal V_N$, denote
$r_u=\sum_{m=0}^N\zeta_mr_m$. The Riesz basis inequality and
\eqref{eq:app_derivative_operator} imply
\begin{equation}\label{eq:app_test_function_estimates}
 \|r_u'\|_2\leq C\|u\|_2,
 \qquad
 \left|\frac{u(x-)+u(x+)}2\right|
 \leq C\sqrt{N+1}\|u\|_2.
\end{equation}
For the second bound, we also use the uniform boundedness of
$v_m(x\pm)$, which follows from the spectral asymptotics and the
finitely many remaining indices.

Since $h_N'$ is orthogonal to $g_0,\ldots,g_N$, integration by
parts gives
\[
 \langle Z-s_N,u\rangle=\langle h_N',r_u\rangle+\langle\mathcal R_N,u\rangle=h_N(x)\langle Z,u\rangle
    -\langle h_N,r_u'\rangle+\langle\mathcal R_N,u\rangle.
\]
Indeed, $[r_u]_x=-\langle u,Z\rangle$. The endpoint terms vanish
because $h_N(0)=0$ and, at $\pi$, either $h_N(\pi)=0$ or
$r_u(\pi)=0$ in the R-D case. Since $p_N$ satisfies the first $N+1$ moment equations,
we have $\langle Z,u\rangle=\langle p_N,u\rangle$, $u\in\mathcal V_N$. Taking
$u=(1-h_N(x))p_N-s_N\in\mathcal V_N$ and applying
the Cauchy--Schwarz inequality, we obtain
\begin{equation}\label{eq:app_projection_comparison}
 \|(1-h_N(x))p_N-s_N\|_2\leq
 C\bigl(\|h_N\|_2+\|\mathcal R_N\|_2\bigr)
 =O(N^{-3/2}).
\end{equation}
Since $\|p_N\|_2\leq\|Z\|_2$, it follows that
$\|p_N-s_N\|_2=O(N^{-1})$.

Since $Z-s_N=h_N'+\mathcal R_N$ and $s_N\in\mathcal V_N$,
the Pythagorean identity and orthogonality of the functions $g_n$
give
\[
 \|Z-p_N\|_2^2=\|h_N'+\mathcal R_N\|_2^2-\|p_N-s_N\|_2^2=\frac\pi2\sum_{n>N}|\theta_n|^2+O(N^{-2}).
\]
Here the error is $O(N^{-2})$ because
$\|h_N'\|_2=O(N^{-1/2})$, $\|\mathcal R_N\|_2=O(N^{-3/2})$,
and $\|p_N-s_N\|_2=O(N^{-1})$.
Together with \eqref{eq:app_coefficient_tail}, this proves
$N\|Z-p_N\|_2^2\to J^2/\pi$, as required.
\end{proof}

\begin{proof}[Proof of Proposition~\ref{prop:diagonal_mean}]
Retain the notation of the preceding proof and denote
\[
 B_N=\frac{p_N(x-)+p_N(x+)}2,\qquad
 B=\frac{Z(x-)+Z(x+)}2.
\]
Since $Y$ has $H^1$ branches, it has bounded variation, including
its possible jump at $x$. The Dirichlet--Jordan theorem
\cite[Vol.~I, Chapter~II, Theorem~8.1]{Zygmund1988} gives
\[
 \sum_{n\ge0}\theta_ng_n(x)=\frac{Y(x-)+Y(x+)}2.
\]
For the half-integer system, apply the theorem after even reflection
across $0$ and odd reflection across $\pi$.

By \eqref{eq:app_test_function_estimates} and
\eqref{eq:app_projection_comparison},
\[
 (1-h_N(x))B_N
 =\frac{s_N(x-)+s_N(x+)}2+O(N^{-1}).
\]
The omitted part of the $R$-series at either one-sided value is
$O(N^{-1})$, by \eqref{eq:app_series_tails} and
\eqref{eq:app_coefficient_tail}. Using $Z=Y+R$ and the midpoint
formula above gives
\[
 (1-h_N(x))B_N
 =B-\sum_{n>N}\theta_n\cos(k_nx)+O_x(N^{-1}).
\]
The right-hand side is bounded, and $h_N(x)=O(N^{-1})$.
It follows that $B_N$ is bounded and $h_N(x)B_N=O(N^{-1})$.
Substitution of \eqref{eq:app_theta_asymptotic}, with
\eqref{eq:app_abel_tails}, now yields
\begin{equation}\label{eq:app_projection_mean_tail}
 B_N-B=-\sum_{n>N}\theta_n\cos(k_nx)+O_x(N^{-1})=-\sum_{n>N}\frac{\eta_n\cos(k_nx)}{k_n}+O_x(N^{-1}).
\end{equation}
Here the contribution involving $J$ is a constant multiple of
$\sum_{n>N}\sin(2k_nx)/k_n$, which is $O_x(N^{-1})$.
The Cauchy--Schwarz inequality therefore gives
\[
 |B_N-B|\leq\frac{C_x}{N}
  +\frac{C}{\sqrt N}\|\{\eta_n\}_{n>N}\|_{\ell^2}
 =o(N^{-1/2}).
\]

Suppose now that $q\in H^1(0,\pi)$. To obtain the stronger
estimate, we prove that $Y=Z-R$ has $H^2$ branches.

For all sufficiently large $n$, define $\tau_n=\rho_n$ and
$\sigma_n=(-1)^n\beta_n$ in the R-R case, and
$\tau_n=\nu_n$, $\sigma_n=(-1)^{n+1}\gamma_n/\nu_n$ in the R-D case.
The spectral asymptotics for $H^1$ potentials recalled in
Subsection~\ref{subsec:completion}, together with the multiplier
identities given there, including \eqref{eq:mixed_multiplier_norming}, give
\[
 \tau_n=k_n+\frac{a}{k_n}+\frac{\xi_n}{k_n^2},\qquad
 \sigma_n=1+\frac{b+\zeta_n}{k_n^2},\qquad
 a=\frac{\Omega}{\pi},\qquad \{\xi_n\},\{\zeta_n\}\in\ell^2,
\]
with a real constant $b$.
Set $d(t)=-t$ on the left branch and $d(t)=\pi-t$ on the right.
On either branch, Taylor's formula gives
\begin{equation}\label{eq:app_H1_remainder}
 r_n(t)=\frac{ad(t)}{k_n}\sin(k_nt)+Q_n(t),
\end{equation}
where
\[
 Q_n(t)=\frac{\xi_nd(t)}{k_n^2}\sin(k_nt)
 +\frac{(b+\zeta_n)\chi_{(x,\pi)}(t)-a^2d(t)^2/2}{k_n^2}\cos(k_nt)+\mathcal E_n(t).
\]
Here $\chi_{(x,\pi)}$ denotes the characteristic function of
$(x,\pi)$. The remainders, including their derivatives on each branch,
satisfy
\[
 \|\mathcal E_n^{(j)}\|_\infty\le Ck_n^{j-3},\qquad j=0,1,2.
\]

Each sine and cosine system with frequencies $k_n$ is orthogonal
in $L^2(0,\pi)$. The sequences $\xi_n$ and $b+\zeta_n$ are bounded.
Consequently, the series $\sum\theta_nQ_n$ converges in $H^2$
on each branch. Indeed, differentiating the leading
terms of $Q_n(t)$ twice gives trigonometric series with square-summable
coefficients, multiplied by polynomials of degree at most two.
The terms with an additional factor $k_n^{-1}$ are controlled by
the Cauchy--Schwarz inequality. The remainder series and its first
two derivatives converge uniformly, since $\sum_{n\ge N_1}\frac{|\theta_n|}{k_n}<\infty$.

Define
\[
 F(t)=\sum_{n\ge N_1}\frac{\theta_n}{k_n}\sin(k_nt).
\]
This series converges in $H^1(0,\pi)$, and
\[
 F'=Y-\sum_{n<N_1}\theta_ng_n.
\]
Since $Y$ already has $H^1$ branches, $F$ has $H^2$ branches.
Summing \eqref{eq:app_H1_remainder} now gives
\[
 R=adF+\sum_{n\ge N_1}\theta_nQ_n
       +\sum_{n<N_1}\theta_nr_n.
\]
Every term on the right has $H^2$ branches. Since $Z$ also has $H^2$ branches, as recalled at the
beginning of this appendix, $Y=Z-R$ has the same regularity.

Integration by parts in the two integrals defining $\eta_n$ gives
\[
 |\eta_n|\leq\frac{2}{\pi k_n}\bigl(|Y'(0)|+|Y'(x-)|+|Y'(x+)|+|Y'(\pi)|+\|Y''\|_{L^1(0,x)}+\|Y''\|_{L^1(x,\pi)}\bigr)
 \leq\frac{C_x}{k_n}.
\]
Using this bound in \eqref{eq:app_projection_mean_tail} and
comparing the sum of $k_n^{-2}$ with an integral, we obtain
\[
 |B_N-B|\leq C_x\sum_{n>N}k_n^{-2}+\frac{C_x}{N}
 =O_x(N^{-1}).
\]
This proves all the assertions.
\end{proof}

\section{An example showing sharpness of the mean estimate
and nonconvergence of derivatives}
\label{app:counterexample}

We consider a Robin--Robin problem with an analytic potential for which
the estimate $O_x(N^{-1})$ for the diagonal means is sharp. The same
example shows that neither differentiating these means nor applying
the quotient formula need give a convergent approximation to the potential.
Consider
\[
 q(x)=\frac{2}{(2\pi-x)^2},\qquad
 h=\frac1{2\pi},\qquad H=-\frac1\pi.
\]
The potential is real analytic on a neighborhood of $[0,\pi]$.
Its left-normalized solution is
\[
 \varphi(\rho,x)=\cos(\rho x)+\frac{\sin(\rho x)}{\rho(2\pi-x)}.
\]
Differentiating, one easily obtains that
\[
 \varphi'(\rho,\pi)+H\varphi(\rho,\pi) =-\rho\sin(\pi\rho).
\]
Consequently,
\[
 \lambda_n=n^2,\qquad \beta_0=2,\qquad  \beta_n=(-1)^n\quad(n\ge1),\qquad \omega=0.
\]
The transmutation kernels are
\[
 K_L(x,t)=\frac1{2\pi-x},\qquad
 K_R(x,t)=-\frac1{2\pi-x}.
\]
Thus $K(x,t)=A(x)=-1/(2\pi-x)$, and the basis functions are
\[
 e_0(t;x)=\begin{cases}1,&0<t<x,\\2,&x<t<\pi,\end{cases}
 \qquad e_n(t;x)=\cos(nt)\quad(n\ge1).
\]

Write the orthogonal projection as
$u_N=c_0e_0+\sum_{n=1}^Nc_n\cos(nt)$. Since the moment
right-hand sides are $-1$ for $n=0$ and zero otherwise, the identities
\[
 \|e_0\|_2^2=4\pi-3x,\qquad
 \langle e_0,\cos(nt)\rangle=-\frac{\sin(nx)}n
\]
give
\[
 c_n=\frac{2c_0\sin(nx)}{\pi n},\qquad c_0=-\frac1{D_N(x)},
\]
where
\[
 D_N(x)=4\pi-3x-\frac2\pi\sum_{n=1}^N\frac{\sin^2(nx)}{n^2}.
\]
Taking the mean of the two diagonal values, we obtain
\begin{equation}\label{eq:example_mean_finite}
 A_N(x)=-\frac1{D_N(x)}
 \left(\frac32+\frac1\pi\sum_{n=1}^N\frac{\sin(2nx)}n\right)
 =\frac{D_N'(x)}{2D_N(x)}.
\end{equation}

At $x_* =\pi/2$, define
\[
 T_N=\sum_{n>N}\frac{\sin^2(n\pi/2)}{n^2}
       =\frac1{2N}+O(N^{-2}),
\]
as follows from \eqref{eq:sum_sin_squate}. Parseval's identity gives
\[
 d_N:=D_N(x_*)=\frac{9\pi}{4}+\frac{2T_N}{\pi},\qquad
 A_N(x_*)=-\frac{6\pi}{9\pi^2+8T_N}.
\]
Since $A(x_*)=-2/(3\pi)$, we find
\[
 A_N(x_*)-A(x_*)
 =\frac{16T_N}{3\pi(9\pi^2+8T_N)}
 =\frac8{27\pi^3N}+O(N^{-2}).
\]
This proves sharpness of \eqref{eq:projection_mean_rate_H1} even
for analytic potentials with $\omega=0$.

We next examine the approximations to the potential obtained by
differentiating the finite means. All sums in
\eqref{eq:example_mean_finite} are finite, so differentiation gives
\begin{equation}\label{eq:example_mean_derivative}
 -2A_N'(x)
 =\left(\frac{D_N'(x)}{D_N(x)}\right)^2
  -\frac{D_N''(x)}{D_N(x)}.
\end{equation}
Parseval's identity for the cosine expansion of $e_0$ gives
\[
 D_N(x)=\frac{(2\pi-x)^2}{\pi}
       +\frac2\pi\sum_{n>N}\frac{\sin^2(nx)}{n^2}
       =\frac{(2\pi-x)^2}{\pi}+O(N^{-1}),
\]
where the remainder is uniform in $x$, since the sum is bounded
by $\sum_{n>N}n^{-2}\le N^{-1}$. In particular, $D_N(x)\ge\pi$.

Twice differentiating the finite expression for $D_N$ and using
the cosine-sum identity in \eqref{eq:trigonometric_sums}, with
$k_n=n$, $l=1$ and $m=N$, we obtain
\[
 D_N''(x)=\frac2\pi
 \left(1-\frac{\sin((2N+1)x)}{\sin x}\right).
\]
Let $I\subset(0,\pi)$ be a closed interval of positive length.
Integrating from $\pi/2$ to $x\in I$ and using
$D_N'(\pi/2)=-3$, we find
\[
 D_N'(x)=-\frac{2(2\pi-x)}{\pi}
 -\frac2\pi\int_{\pi/2}^x
       \frac{\sin((2N+1)t)}{\sin t}\,dt.
\]
The integration intervals remain inside a fixed closed subinterval
of $(0,\pi)$. One integration by parts therefore bounds the integral
by $O_I(N^{-1})$, uniformly for $x\in I$. Consequently,
\[
 D_N'(x)=-\frac{2(2\pi-x)}{\pi}+O_I(N^{-1}).
\]
Substitution into \eqref{eq:example_mean_derivative} yields
\begin{equation}\label{eq:projection_derivative_oscillation}
 -2A_N'(x)-q(x)
 =\frac{2\sin((2N+1)x)}{(2\pi-x)^2\sin x}
  +O_I(N^{-1}),\qquad x\in I.
\end{equation}

At $x_*=\pi/2$, we have
$\sin((2N+1)x_*)=(-1)^N$. Hence
\eqref{eq:projection_derivative_oscillation} gives
\[
 -2A_{2j}'(x_*)\longrightarrow2q(x_*),
 \qquad
 -2A_{2j+1}'(x_*)\longrightarrow0.
\]
Since $q(x_*)=8/(9\pi^2)>0$, these subsequences converge to
different values, and the sequence $\{-2A_N'(x_*)\}$ does not
converge.

Moreover, the approximations do not converge to $q$ in $L^2(I)$.
Indeed, squaring \eqref{eq:projection_derivative_oscillation},
using
\[
 \sin^2((2N+1)x)=\frac{1-\cos(2(2N+1)x)}2,
\]
and integrating the resulting cosine term by parts, we obtain
\[
 \lim_{N\to\infty}\|-2A_N'-q\|_{L^2(I)}^2
 =2\int_I\frac{dx}{(2\pi-x)^4\sin^2x}>0.
\]
Thus, even for this analytic potential, convergence of the finite
means does not imply convergence of the potential approximations
obtained by differentiating them.

We now consider the approximations $\Phi_N$ obtained by integrating
the projections. Write $L(x)=2\pi-x$, so that
$\Phi(x)=2\pi/L(x)$. Integrating the finite expansion of $u_N$
on $(0,x)$ gives
\[
 \Phi_N(x)=1-\int_0^x u_N(x,t)\,dt=\frac{2L(x)}{D_N(x)}.
\]
Since $L^2(x)/\pi\le D_N(x)\le 2L(x)$, the preceding formula
for $D_N$ gives
\[
 1\le\Phi_N(x)\le\Phi(x)\le2,\qquad
 \|\Phi_N-\Phi\|_{L^\infty(0,\pi)}\le\frac4{\pi^2N},
 \qquad N\ge1.
\]
The estimates for $D_N$ and $D_N'$ also give
$D_N'/D_N=-2/L+O_I(N^{-1})$. Differentiating the expression
for $\Phi_N$ and using \eqref{eq:example_mean_derivative}, we obtain
\[
 \frac{\Phi_N''}{\Phi_N}
 =-2A_N'
  +\frac{D_N'}{D_N}
   \left(\frac{D_N'}{D_N}+\frac2L\right)
 =-2A_N'+O_I(N^{-1}).
\]
Thus the quotient has the same leading oscillation as the
differentiated means. At $x_* =\pi/2$, we have
$\Phi_N(x_*)\to4/3$ and $\Phi''(x_*)=32/(27\pi^2)>0$.
Hence \eqref{eq:projection_derivative_oscillation} implies
\[
 \Phi_{2j}''(x_*)\longrightarrow\frac{64}{27\pi^2}
       =2\Phi''(x_*),\qquad
 \Phi_{2j+1}''(x_*)\longrightarrow0.
\]
Consequently, neither the second derivatives nor the potential
approximations $\Phi_N''/\Phi_N$ converge in this example.

For comparison, take $m_L=m_R=0$ in \eqref{eq:KN_ansatz},
retaining one Legendre term on each branch. The first two spectral
pairs, $(\lambda_0,\beta_0)=(0,2)$ and
$(\lambda_1,\beta_1)=(1,-1)$, give the moment equations
\[
 a_0+2b_0=-1,\qquad
 \sin x\left(\frac{a_0}{x}-\frac{b_0}{\pi-x}\right)=0.
\]
For $0<x<\pi$, their unique solution is
\[
 a_0(x)=-\frac{x}{L(x)},\qquad
 b_0(x)=-\frac{\pi-x}{L(x)}.
\]
Hence the piecewise Legendre approximation equals $K(x,t)=-1/L(x)$,
and $1-a_0(x)=2\pi/L(x)=\Phi(x)$. Both recovery formulas therefore
give the exact potential for this example.

\end{document}